\documentclass[12pt]{article}
\usepackage{geometry} 
\usepackage{amsmath, amssymb, amsthm, mathtools, mathdots}
\allowdisplaybreaks[4]
\usepackage{graphicx}
\usepackage{color}
\usepackage{algorithm}
\usepackage{algorithmic}
\usepackage[numbers,sort&compress]{natbib}
\usepackage{booktabs}
\usepackage{tikz}
\usepackage{shuffle}
\usepackage{lipsum} 
\usetikzlibrary{decorations.pathreplacing}
\usepackage{ytableau}
\usepackage{cancel}
\usepackage{enumitem}
\usepackage{xcolor}
\usepackage[hidelinks]{hyperref}
\ytableausetup{boxsize=1.8em}
\usepackage{booktabs,longtable}

\theoremstyle{definition}
\newtheorem{theorem}{Theorem}[section]
\newtheorem{thm}[theorem]{Theorem}
\newtheorem{lemma}[theorem]{Lemma}
\newtheorem{prop}[theorem]{Proposition}
\newtheorem{coro}[theorem]{Corollary}
\newtheorem{remark}[theorem]{Remark}
\newtheorem{example}[theorem]{Example}

\newtheorem{definition}[theorem]{Definition}

\newcommand{\R}{\mathbb{R}}

\newcommand{\Z}{\mathbb{Z} }
\newcommand{\Q}{\mathbb{Q}}

\newcommand {\cala}{{\mathcal {A}}}
\newcommand {\calb}{{\mathcal{B}}}
\newcommand {\calc}{{\mathcal {C}}}
\newcommand {\cald}{{\mathcal {D}}}

\newcommand {\calr}{{\mathcal {R}}}
\newcommand {\cals}{{\mathcal {S}}}

\newcommand {\calv}{{\mathcal {V}}}
\newcommand {\calw}{{\mathcal {W}}}

\newcommand {\calz}{{\mathcal {Z}}}
\newcommand{\delete}[1]{}

\font\cyrs=wncyr7
\newcommand{\shap}{{\mbox{\cyrs X}}}

\newcommand{\rmsupp}{{\rm supp}}
\newcommand{\rmsuppu}{{\rm suppu}}
\newcommand{\rmsuppl}{{\rm suppl}}
\providecommand{\rmsuppb}{{\rm suppb}}

\newcommand{\ssyt}{\text{SSYT}}
\newcommand{\syt}{\text{SYT}}
\newcommand{\comp}{\text{comp}}
\newcommand{\Des}{\text{Des}}

\newcommand{\bfx }{{\bf x}}
\newcommand{\frakf }{{\mathfrak F}}

\title{Ordered shuffle and ordered quasi-shuffle products}

\author{
Ming Liu\thanks{School of Mathematics, Sichuan University, Chengdu, 610064, P. R. China. E-mail: \texttt{liuming9@stu.scu.edu.cn}}
\and
Haozhi Zeng\thanks{School of Mathematics and Statistics, Huazhong University of Science and Technology, Wuhan, 430074, P. R.  China.
E-mail: \texttt{zenghaozhi@icloud.com}}
\and
Bin Zhang\thanks{School of Mathematics, Sichuan University, Chengdu, 610064, P. R. China. E-mail: \texttt{zhangbin@scu.edu.cn}}
}

\date{\today}
\begin{document}
\renewcommand{\contentsname}{Contents}
\renewcommand{\tablename}{Table}
\renewcommand{\proofname}{Proof.}

\maketitle

\begin{abstract}
With the geometry intuition from cones and subdivisions of their Minkowski sum, we introduce an ordered shuffle product on words with relations and an ordered quasi-shuffle product on block words over a partially ordered alphabet. Then we apply these results to the study of Schur functions by interpreting them as formal sums over the positive lattice points of their Young cones.
The ordered shuffle products of the row words and of the column words of a Young diagram give the same subdivision of the corresponding Young cone into partially open Chen cones. 
The ordered quasi-shuffle product of the column words further refines this subdivision into block cones.
From these two subdivisions, the classical expansions of Schur functions in terms of fundamental and monomial quasisymmetric functions are recovered.
\end{abstract}


\tableofcontents

\section{Introduction}

\subsection{Motivation}

Schur functions are key objects  in algebraic combinatorics and representation theory, where they occur as characters of irreducible polynomial representations of general linear groups~\cite{Macdonald1995,Fulton1997}. They also arise in algebraic geometry and algebraic topology through the Schubert calculus and the cohomology of Grassmannians~\cite{Fulton1997,AndersonFulton2023}, and in integrable systems through expansions of the KP $\tau$-functions~\cite{HarnadBalogh2021}.
For a partition $\lambda=(\lambda_1,\ldots,\lambda_k)$ of a positive integer $m$, the Schur function associated with $\lambda$ is given by
\begin{equation}\label{eq:schur}
 s_\lambda(\bfx)=\sum_{T\in\ssyt(\lambda)}\prod_{(i,j)\in D_\lambda}x_{T(i,j)},
 \qquad \bfx=(x_1,x_2,\ldots),
\end{equation}
where $D_\lambda$ is the Young diagram of $\lambda$ and $\ssyt(\lambda)$ is the set of semistandard Young tableaux of shape $\lambda$. 

As is well known, the algebra $\mathrm{Sym}$ of symmetric functions over $\Q$ is a subalgebra of the algebra $\mathrm{QSym}$ of quasisymmetric functions over $\Q$.
The latter has two distinguished homogeneous bases, the monomial quasisymmetric functions $M_\alpha$ and the fundamental quasisymmetric functions $F_\alpha$, both indexed by compositions $\alpha$. The theory of $P$-partitions of Stanley~\cite{Stanley1972} and its connection with quasisymmetric functions developed by Gessel~\cite{Gessel1984} give the expansion
$$s_\lambda(\bfx)=\sum_{T\in\syt(\lambda)}F_{\comp_m(\Des(T))}(\bfx).$$
Here $\syt(\lambda)$ denotes the set of standard Young tableaux of shape $\lambda$, $\Des(T)$ consists of those $j\in\{1,\ldots,m-1\}$ for which $j+1$ occurs in a higher row than $j$, and $\comp_m(D)$ is the composition of $m$ with set of partial sums $D$. 
On the other hand, combining the classical expansion of Schur functions in monomial symmetric functions \cite[Ch.~I, \S6]{Macdonald1995} with the identity $m_\mu=\sum_{\alpha^+=\mu}M_\alpha$ \cite[Eq.~(4)]{Gessel1984} gives
$$ s_\lambda(\bfx) =\sum_{\alpha\vDash m}K_{\lambda,\alpha^+}M_\alpha(\bfx),$$
where $\alpha^+$ is the decreasing rearrangement of $\alpha$ and $K_{\lambda,\alpha^+}$ is the corresponding Kostka number. We recover this expansion in Corollary~\ref{cor:oqs-schur-monomial} below.
The two expansions are related by the refinement formula
\begin{equation*}
 F_\beta=\sum_{\substack{\alpha\vDash m\\ D(\beta)\subseteq D(\alpha)}}M_\alpha,
 \qquad
 K_{\lambda,\alpha^+} =\#\{T\in\syt(\lambda)\mid\Des(T)\subseteq D(\alpha)\},
\end{equation*}
where $D(\alpha)$ is the set of proper partial sums of $\alpha$.

These formulas are elegant and obviously full of structures. So we have a natural question: what is the precise structure behind these expansions? We try to answer this question algebraically.

\subsection{Our approach}
Our start point is a simple observation:
The defining equation~\eqref{eq:schur} for a Schur function can be interpreted as a formal sum over the positive lattice points of a partially open rational polyhedral cone, which we call the Young cone,
\begin{equation*}
 T_\lambda=\left\{t\in\R_{\ge 0}^{D_\lambda}\;\middle|\;  t_{i,j}\le t_{i+1,j},\quad t_{i,j}<t_{i,j+1}\, \text{whenever both cells involved belong to }D_\lambda\right\}.
\end{equation*}
This gives us geometry intuition to handle the structures for Schur functions.

Rational polyhedral cones are central objects in combinatorics~\cite{Ziegler1995}, in algebraic geometry~\cite{Fulton1993}, and in number theory~\cite{GPZ2014}. Rational polyhedral cones are simple and intuitive objects with natural operatons: subdivisions. The subdivisions carries rich structures. For an example, Guo-Paycha-Zhang~\cite{GPZ2014} interprete the shuffle and quasi-shuffle relations of multiple zeta values in terms of subdivisions of closed and open cones, respectively.

In this paper we adopt the similar idea to study the structures behind Schur functions. Schur functions are formal sums over Young cones, we can consider different types of subdivisions for Young cones:
\begin{itemize}
    \item Subdivisions by partially open Chen cones, which leads to the expansion of a Schur function in terms of foundamental quasisymmetric functions.
    \item Subdivisions by block cones, which leads to the expansion of a Schur function in terms of monomial quasisymmetric functions.
    \item Subdivisions by block cones, on which we can recover the Littlewood-Richardson rule for Schur functions~\cite{LR1934} in our next paper \cite{LZ2027}. 
\end{itemize}
These types of cones can be expressed by special inequalities, thus by words (with relations) in ordered alphabets, the special chosen subdivision process then can be translated to ordered shuffle and ordered quasi-shuffle products. This gives algebraic framework for the expessions of Schur functions.

The shuffle product and quasi-shuffle product are basic multiplication in algebra, combinatorics and number theory. The classical shuffle product arises naturally from the multiplication of iterated integrals~\cite{Chen1977}. 
Hoffman~\cite{Hoffman2000} defines the quasi-shuffle product on  an alphabet with a commutative  associative multiplication. For the alphabet of positive integers under addition, the map $\alpha\mapsto M_\alpha$ identifies the resulting quasi-shuffle algebra with $\mathrm{QSym}$. Hoffman and Ihara~\cite{HoffmanIhara2017} developed the theory of quasi-shuffle algebras without the grading restriction, and studied their Hopf algebra structures and the linear operators induced by formal power series. In number theory, Guo and Zhang used these products in the renormalization of multiple zeta values~\cite{GZ2008} and in a unified Rota--Baxter algebra construction of the shuffle relations of multiple polylogarithms and regularized multiple zeta values~\cite{GZ2010}. More recently, two-parameter versions of these products have arisen in the study of sums signatures and quasisymmetric functions indexed by matrix compositions~\cite{DS2026,ST2026}.

But to apply these products to the study of Schur functions, in particular to express the geometric intuitioin of subdivision of cones, however, there are two additional features to take into account. 
\begin{itemize}
    \item First, the letters, which correspond to cells of a Young diagram, are subject to a partial order. In shuffling words associated with different rows or columns, one needs to preserve the order of comparable cells. So we work with ordered alphabets.
    \item Second, one needs to distinguish weak inequalities from strict inequalities and, in the quasi-shuffle case, to keep track of the cells whose entries are equal. For this purpose, we work in the locality setting~\cite{CGPZ2019}.
\end{itemize}

We first consider locality words with relations, namely words of the form
$$ w=x_{a_1}R_1x_{a_2}\cdots R_{n-1}x_{a_n},\qquad R_i\in\{<,\le\},$$
where the letters $a_1,\ldots,a_n$ are pairwise distinct, which is the locality condition. 
By choosing an ordered lift of each independent pair of words with relations and applying the classical shuffle product, we obtain a shuffle product $\shap_{\calr}$ which retains the information on the relations between adjacent letters.

For example, for distinct letters $a$ and $b$, we have
$$ x_a\,\shap_{\calr}\,x_b=(x_a\le x_b)+(x_b<x_a).$$
In contrast to the usual shuffle product, this product is in general not commutative. Geometrically, the above identity corresponds to the subdivision of the region $\{t_a,t_b\ge 0\}$ into the two regions $\{0\le t_a\le t_b\}$ and $\{0\le t_b<t_a\}$. More generally, the shuffle product on words with relations corresponds to a subdivision of the Minkowski sum of two independent partially open Chen cones (Proposition~\ref{prop:RtoC}). This makes similar use of the geometric point of view on shuffle and quasi-shuffle products in~\cite{GPZ2014}.

When the alphabet is partially ordered, we obtain the ordered shuffle products by composing the respective shuffle products with the projections onto the spaces of ordered words. A key observation is that non-ordered words span a two-sided locality ideal. Hence the projected products are still associative on pairwise independent elements. Moreover, the ordered shuffle product can be computed recursively.

To apply this construction to a Schur function, we take the partially ordered alphabet $\cald=\Z_{\ge 1}^2$ with the coordinatewise partial order:
$$(i_1,j_1)\preceq (i_2,j_2) \iff i_1\le i_2, \,j_1\le j_2.$$
For a partition $\lambda =(\lambda _1, \cdots, \lambda _k)$,  the row $j$ and the column $i$ of $D_\lambda$, we consider the respective words
$$ r_j=(x_{1,j}\le\cdots\le x_{\lambda_j,j}),\qquad c_i=(x_{i,1}<\cdots<x_{i,\mu_i}),$$
where $\widetilde\lambda=(\mu_1,\ldots,\mu_l)$ is the conjugate partition of $\lambda$. We show that the row product and the column product give the same sum of words with relations (Propositions~\ref{pp:RowExp} and~\ref{prop:column-D}):
$$ r_\lambda:=r_k\,\bar{\shap}_{\calr}\,\cdots\,\bar{\shap}_{\calr}\,r_1 =c_1\,\bar{\shap}_{\calr}\,\cdots\,\bar{\shap}_{\calr}\,c_l=:c_\lambda =\sum_{v\in\calv_\lambda}v.$$
The set $\calv_\lambda$ indexes a subdivision of the Young cone $T_\lambda$. The corresponding partially open Chen cones recover the decomposition by linear extensions in the theory of $P$-partitions (Corollary~\ref{cor:StoFrow}):
$$ s_\lambda(\bfx)=(\frakf_m\circ C)(r_\lambda)=(\frakf_m\circ C)(c_\lambda) =\sum_{v\in\calv_\lambda}F_{\comp_m(D(v))}(\bfx).$$

To obtain the expansion in the monomial quasisymmetric basis, we further consider words whose letters are nonempty finite subsets of the base alphabet. Such a word is called a block word.
When its blocks are pairwise disjoint, it is called a locality block word and encodes a sequence of blocks on each of which the coordinates are equal, with their common values strictly increasing from block to block.
The quasi-shuffle product of two independent locality block words corresponds to a subdivision of the Minkowski sum of their associated block cones.

The key modification of the subdivision is to treat the places of equality as a separate piece in base alphabet. For example,
$$ x_a\star x_b=x_ax_b+x_bx_a+x_{\{a,b\}},$$
where the three terms correspond, respectively, to $\{0\le t_a<t_b\}$, $\{0\le t_b<t_a\}$ and $\{0\le t_a=t_b\}$. By keeping the block words whose level maps preserve the partial order, we obtain the ordered quasi-shuffle product $\bar\star$. At each step of the recursion, a candidate first block is admitted precisely when it is a lower order ideal of the set of remaining letters.

Let $d_i=x_{i,1}\cdots x_{i,\mu_i}$ be the block word with singleton blocks associated with column $i$. Then we show that
\begin{equation*}
 d_\lambda:=d_1\,\bar\star\,\cdots\,\bar\star\,d_l=\sum_{w\in\calb_\lambda}w,
 \qquad
 T_\lambda=\bigsqcup_{v\in\calv_\lambda}C(v)=\bigsqcup_{w\in\calb_\lambda}C_{\calb}(w),
\end{equation*}
where $\calb_\lambda$ is the set of ordered block words with base support $D_\lambda$ whose level maps are strictly increasing along columns. The second subdivision refines the first one (Proposition~\ref{prop:oqs-column-decomposition}). Writing $\alpha(w)$ for the composition given by the sizes of the blocks of $w$, we obtain
$$ s_\lambda(\bfx)=(\frakf_m\circ C_{\calb})(d_\lambda)=\sum_{w\in\calb_\lambda}M_{\alpha(w)}(\bfx).$$
Comparing the two subdivisions yields (Corollary~\ref{cor:oqs-schur-monomial})
$$ K_{\lambda,\alpha^+}=\#\{w\in\calb_\lambda\mid\alpha(w)=\alpha\} =\#\{v\in\calv_\lambda\mid D(v)\subseteq D(\alpha)\},\qquad \alpha\vDash m,$$
where $D(\alpha)$ is the set of partial sums of $\alpha$, excluding the total sum $m$. 
The classical expansions of Schur functions are thus realized through two locality algebra constructions that are compatible on the column words of Young diagrams.

\subsection{Outline of the paper}
With the motivation and ideas above, this paper is organized as follows.

In Section~\ref{sec:preliminaries}, we recall the locality algebra framework, in which products are defined on independent pairs, and introduce the formal power series on rational polyhedral cones. The identification $s_\lambda=\frakf_m(T_\lambda)$ and the descriptions of $F_\alpha$ and $M_\alpha$ provide the link between geometric subdivisions and identities of quasisymmetric functions.

 We introduce locality words, double locality words and words with relations in order to encode both weak and strict inequalities in Section~\ref{s:Shuffleproducte}. Using ordered lifts, we construct an associative locality product $\shap_{\calr}$ and its recursion. Proposition~\ref{prop:RtoC} identifies this product with a disjoint subdivision of the Minkowski sum of independent partially open Chen cones.

In Section~\ref{sec:schurtoF} we impose the partial order on the alphabet that encodes the comparability relations of cells of a Young diagram. The two-sided locality ideal of non-ordered words yields the ordered shuffle products by projection, and the admissibility of minimal first letters gives their recursions. Propositions~\ref{pp:RowExp} and~\ref{prop:column-D} establish the row and column decompositions of a Young cone, yielding the same fundamental quasisymmetric expansion of $s_\lambda$.

Finally, in Section~\ref{sec:ordered-quasi-shuffle} we use block words to record equality of localitions and construct the ordered quasi-shuffle product $\bar\star$ by merging admissible blocks. The column decomposition by block cones and its refinement of the Chen cone decomposition (Proposition~\ref{prop:oqs-column-decomposition}) yield the monomial quasisymmetric expansion of $s_\lambda$ and the two counting formulas for the Kostka numbers in Corollary~\ref{cor:oqs-schur-monomial}.

\section{Preliminaries}\label{sec:preliminaries}
\subsection{Locality algebras}\label{ss:algloc}

We will use locality structure to explore structures for Schur functions, let us recall the basic definitions from \cite{CGPZ2019}.

\begin{enumerate}
\item A {\bf locality set} is a pair $(X,\top)$ consisting of a set $X$ and a symmetric binary relation
$$ \top := X\times_{\top}X \subseteq X\times X,$$
called the {\bf locality relation} on $X$.
For $x_1,x_2\in X$, we write $x_1\, \top\, x_2$ if $(x_1,x_2)\in\top$ and say that $x_1$ and $x_2$ are independent.
The {\bf polar subset} of $U\subseteq X$ is defined by
$$ U^\top := \{x\in X \mid (x,u)\in\top \text{ for all } u\in U\}.$$

\item Let $(X,\top_X)$ and $(Y,\top_Y)$ be locality sets. Two maps $f,g\colon X\to Y$ are said to be {\bf independent}, if
$$ x_1\mathrel{\top_X}x_2 \quad\Longrightarrow\quad f(x_1)\mathrel{\top_Y}g(x_2) \qquad (\forall\ x_1,x_2\in X).$$
A map $f$ is called a {\bf locality map} if it is independent of itself.

\item A {\bf locality vector space} over a field $K$ is a $K$-vector space $V$ equipped with a locality relation $\top$ compatible with the linear structure of $V$, in the sense that $U^\top$ is a linear subspace of $V$ for every subset $U\subseteq V$.

\item A {\bf locality algebra} over a field $K$ consists of a locality vector space $(A,\top)$ over $K$ and a multiplication defined on independent pairs,
$$m_A\colon A\times_{\top}A\longrightarrow A, \qquad (u,v)\longmapsto u\cdot v,$$
subject to the three axioms below.
\begin{enumerate}[label=(\roman*)]
\item {\bf Stability of polar subsets.}
For all pairwise independent $u,v,w\in A$, we have
$$ (u\cdot v)\,\top\, w.$$

\item {\bf Locality bilinearity.}
If $u,v,w\in A$ satisfy $u\, \top\, w$ and $v\, \top\, w$, then for all $\alpha,\beta\in K$,
$$(\alpha u+\beta v)\cdot w= \alpha(u\cdot w)+\beta(v\cdot w),\qquad 
 w\cdot(\alpha u+\beta v)= \alpha(w\cdot u)+\beta(w\cdot v).$$

\item {\bf Locality associativity.}
For all pairwise independent $u,v,w\in A$, we have
$$ (u\cdot v)\cdot w=u\cdot(v\cdot w).$$

\end{enumerate}
In addition, if $u\cdot v=v\cdot u$ for all independent $u,v\in A$, then $A$ is {\bf locality commutative}.

\item A {\bf unital locality algebra} is a locality algebra $(A,\top,m_A)$ with a unit $1_A\in A$ such that, for every $u\in A$, we have $1_A\, \top\, u$ and
$$1_A\cdot u=u\cdot 1_A=u.$$

\item Let $(A,\top_A)$ be a locality vector space and let $B$ be a linear subspace of $A$. Set
$$\top_B := \top_A\cap(B\times B).$$
Then $(B,\top_B)$ is called a {\bf locality subspace} of $A$.
If, moreover, $(A,\top_A,m)$ is a locality algebra and $m(\top_B)\subseteq B$, then $(B,\top_B,m)$ is called a {\bf locality subalgebra} of $A$.

\item Let $(A,\top,m)$ be a locality algebra and let $I$ be a linear subspace of $A$. We call $I$ a {\bf two-sided locality ideal} of $A$ if $a\cdot h\in I$ and $h\cdot a\in I$ whenever $a\in A$, $h\in I$, and $a\, \top\, h$.

\item Let $A$ be a locality algebra with a grading $A=\bigoplus_{n\geq 0}A_n$. We call $A$ a {\bf graded locality algebra} if
$$m_A\bigl((A_m\times A_n)\cap\top_A\bigr)\subseteq A_{m+n} \qquad\text{for all } m,n\in\Z _{\geq 0}.$$
A graded locality algebra $A$ is said to be {\bf connected} if it is unital and $A_0=K\cdot 1_A$.

\item A {\bf locality algebra homomorphism} between locality algebras $(A_1,\top_1)$ and $(A_2,\top_2)$ is a linear locality map $\varphi\colon A_1\to A_2$ that preserves products of independent pairs. Thus, for $a,b\in A_1$,
$$ a\mathrel{\top_1}b  \quad\Longrightarrow\quad \varphi(a\cdot b)=\varphi(a)\cdot\varphi(b).$$
For unital algebras we call $\varphi$ a {\bf unital locality algebra homomorphism} if it also satisfies $\varphi(1_{A_1})=1_{A_2}$.
\end{enumerate}

Every locality set $(X,\top)$ gives naturally a locality vector space $\Q X$, which is the vector space over $\Q$ with basis $X$. For $f,g\in\Q X$, write their expansions in the basis $X$ as
$$ f=\sum_{x\in X}c_x x,\qquad g=\sum_{y\in X}d_y y.$$
Define
$$ f\, \top\, g \quad\Longleftrightarrow\quad \bigl(\forall\,x,y\in X,\; c_xd_y\ne 0  \ \Longrightarrow\ x\, \top\, y\bigr).$$
This is the {\bf linear extension} of $\top$ to $\Q X$. For every $U\subseteq\Q X$, we have
$$ U^\top=\operatorname{span}_{\Q} \{x\in X\mid x\, \top\, u \text{ for all } u\in U\}.$$
Thus $(\Q X,\top)$ is a locality vector space.
For any subset $Y\subseteq X$, restrict the locality relation on $X$ to $Y$ and extend it linearly to $\Q Y$ as above.
Then $(\Q Y,\top)$ is a locality subspace of $(\Q X,\top)$.

\subsection{Rational convex polyhedral cones}
To develop geometric intuition for our objects of study in this paper, we work with convex polyhedral cones,  or simply cones.

For vectors $v_1,\ldots,v_k$ in a real vector space $V$, we write the {\bf closed cone} generated by these vectors and its {\bf support space} as 
$$C:=\langle v_1,\ldots,v_k\rangle=\sum_{i=1}^k\R_{\ge 0}v_i, \qquad \rmsupp(C):=\sum_{i=1}^k\R v_i.$$

We work over an alphabet $\cala$. Let $\Z^\cala$ be the free abelian group generated by $\cala$ and let $\R^\cala$ be the real vector space with basis indexed by $\cala$.
Explicitly,
$$\Z^\cala:=\bigoplus_{a\in\cala}\Z e_a, \qquad  \R^\cala:=\bigoplus_{a\in\cala}\R e_a,$$
where $e_a $ is the basis element corresponding to $a\in \cala $. We are mostly interested in {\bf rational cones}, that is, cones in $\R^\cala$ generated by finitely many vectors in $\Z^\cala$.

For a cone $C=\langle v_1,\ldots,v_k\rangle$ in $\R^\cala$, there exists a finite subset $I\subseteq\cala$ such that
$$ v_1,\ldots,v_k\in\R^I=\bigoplus_{a\in I}\R e_a\subseteq\R^\cala.$$
By the equivalence of the generator and half-space representations of polyhedral cones~\cite[Theorem~1.3]{Ziegler1995}, we have
$$ C=\left\{t\in\R^I \;\middle|\; u_j(t)\ge 0,\quad 1\le j\le s\right\},$$
where $u_1,\ldots,u_s$ are linear functionals on $\R^I$.
If $C$ is rational, these functionals can be chosen to have rational coefficients (see~\cite{GPZ2014}).
Replacing some of the weak inequalities $\ge$ by strict inequalities $>$ yields what we call a {\bf partially open cone}.
Thus a cone can be described by a system of linear inequalities in finitely many variables and gives a geometric interpretation of that system.

In particular, let $a_1,\ldots,a_k\in\cala$ be pairwise distinct letters.
The closed cone generated by
$$ e_{a_1},\quad e_{a_1}+e_{a_2},\quad\ldots,\quad  e_{a_1}+\cdots+e_{a_k}$$
is called a {\bf closed Chen cone}. Its half-space representation is
$$C=\left\{t\in\R_{\ge 0}^{\{a_1,\ldots,a_k\}} \;\middle|\; t_{a_1}\ge\cdots\ge t_{a_k}\right\}.$$
For any $D\subseteq\{1,\ldots,k-1\}$, we call the set
$$\left\{t\in\R_{\ge 0}^{\{a_1,\ldots,a_k\}} \;\middle|\;  t_{a_1}\ge\cdots\ge t_{a_k}\ge 0,\quad  t_{a_s}>t_{a_{s+1}}\ (s\in D)\right\}$$
a {\bf partially open Chen cone}.
Taking $D=\varnothing$ recovers the closed Chen cone above.
By convention, $\{0\}$ is the trivial Chen cone.
We denote by $\calc\cala$ the set of all partially open Chen cones defined above, together with the trivial Chen cone.

One natural way to study a rational cone is to sum over its lattice points. Here we take these sums formally.
Let $\bfx=(x_1,x_2,\ldots)$ be a sequence of indeterminates and set $x_0=1$.
For a lattice point $\vec n=(n_a)_{a\in\cala}\in\Z^\cala$ with nonnegative coordinates, write
$$\bfx^{\vec n}:=\prod_{a\in\cala}x_{n_a},$$
where all but finitely many factors are equal to $1$.

\begin{definition}\label{def:pointsgeneratseries}
Fix a finite set $I\subseteq\cala$. For $C\subseteq\R_{\ge 0}^I$, we define the formal power series associated with $C$ by
$$\frakf(C):=\sum_{\vec n\in C\cap\Z^I}\bfx^{\vec n}$$
and write $\frakf_k(C)$ for the homogeneous component of degree $k$.
\end{definition}

We interpret this sum coefficientwise, allowing infinitely many distinct monomials of a given degree.
Any two lattice points that yield the same monomial differ only by a permutation of their coordinates. Hence the coefficient of each monomial is at most $|I|!$.

Since $x_0=1$, we have
$$ \deg\bfx^{\vec n}=\#\{a\in I\mid n_a>0\}\le |I|.$$
It follows that
\begin{equation}\label{eq:coneshomo}
\frakf(C)=\sum_{k=0}^{|I|}\frakf_k(C),\qquad \frakf_{|I|}(C)=\sum_{\vec n\in C\cap\Z_{\ge 1}^I}\bfx^{\vec n}.
\end{equation}
Extending $\frakf$ and each $\frakf_k$ linearly from the basis $\calc\cala$ gives linear maps from $\Q\calc\cala$ to the space of formal power series.

Suppose $C=\bigsqcup_{\nu\in\Lambda}C_\nu\subseteq\R_{\ge 0}^I$, only finitely many of the series $\frakf(C_\nu)$ contain any given monomial. Hence
\begin{equation}\label{eq:seriesdisjointunion}
\frakf(C)=\sum_{\nu\in\Lambda}\frakf(C_\nu),\qquad    \frakf_k(C)=\sum_{\nu\in\Lambda}\frakf_k(C_\nu)\quad(k\ge 0).
\end{equation}

\subsection{Compositions and quasisymmetric functions}
We recall the basic definitions of compositions and partitions,  alongside those of the associated formal power series and functions. For further details, see \cite{Gessel1984,Macdonald1995,Hoffman2000}.

For a positive integer $m$, write $[m]:=\{1,\ldots,m\}$, and set $[0]:=\varnothing$. 
A sequence $\alpha=(\alpha_1,\ldots,\alpha_r)$ of positive integers is called a {\bf composition} of $m$ of length $r$, written $\alpha\vDash m$, if $\alpha_1+\cdots+\alpha_r=m$.
Its set of partial sums is defined by
$$D(\alpha):=\{\alpha_1,\alpha_1+\alpha_2,\ldots, \alpha_1+\cdots+\alpha_{r-1}\}\subseteq[m-1].$$

By convention, the empty composition $\varnothing$ is the unique composition of $0$, and $D(\varnothing)=\varnothing$.
For $m\ge 1$ and $D\subseteq[m-1]$, let $\comp_m(D)$ denote the unique composition $\alpha\vDash m$ such that $D(\alpha)=D$.
We set $\comp_0(\varnothing)=\varnothing$.

Let $\alpha=(\alpha_1,\ldots,\alpha_r)$ and $\beta=(\beta_1,\ldots,\beta_s)$ be compositions of $m$.
We say that $\alpha$ is a {\bf refinement} of $\beta$ if there exist integers $0=j_0<j_1<\cdots<j_s=r$ such that
$$\beta_h=\sum_{i=j_{h-1}+1}^{j_h}\alpha_i\qquad(1\le h\le s).$$
Equivalently,
$$ \alpha\text{ is a refinement of }\beta \quad\Longleftrightarrow\quad D(\beta)\subseteq D(\alpha).$$

Now set $\calz=\Z_{\ge 1}$. For  $\alpha\vDash m$ with $m\ge 1$, the partially open Chen cone associated with $\alpha$ is
$$C_\alpha:=\left\{t\in\R_{\ge 0}^m\subseteq\R^\calz\;\middle|\;  t_1\le\cdots\le t_m,\quad t_j<t_{j+1}\ (j\in D(\alpha))\right\}.$$
For the empty composition we take $C_{\varnothing}:=\{0\}$.

\begin{definition}\label{def:quasisymmetricfunc}
For $\alpha=(\alpha_1,\ldots,\alpha_r)\vDash m$ with $m\ge 1$,  the {\bf monomial quasisymmetric function} and the {\bf fundamental quasisymmetric function} indexed by $\alpha$ are defined, respectively, by
$$M_\alpha(\bfx):=\sum_{0<i_1<\cdots<i_r} x_{i_1}^{\alpha_1}\cdots x_{i_r}^{\alpha_r},$$
$$F_\alpha(\bfx):= \sum_{\substack{1\le i_1\le\cdots\le i_m\\   i_j<i_{j+1}\ (j\in D(\alpha))}}  x_{i_1}\cdots x_{i_m}=\frakf_m(C_\alpha).$$
For $m=0$ we have $M_{\varnothing}=F_{\varnothing}=1$.
\end{definition}

\begin{remark}
In general,
$$F_\alpha\ne\frakf(C_\alpha).$$
Indeed, $F_\alpha$ is only the homogeneous component of degree $m$ of $\frakf(C_\alpha)$.
\end{remark}

The $\Q$-algebra $\mathrm{QSym}$ of quasisymmetric functions
has two homogeneous bases $\{M_\alpha\}_\alpha$ and
$\{F_\alpha\}_\alpha$, related by the following refinement
formula~\cite[Eq.~(2)]{Gessel1984}.

\begin{prop}
For each $\beta\vDash m$, we have
\begin{equation}\label{eq:fmrefinement}
 F_\beta(\bfx) =\sum_{\substack{\alpha\vDash m\\ D(\beta)\subseteq D(\alpha)}}M_\alpha(\bfx).
\end{equation}
\end{prop}

\subsection{Partitions and Schur functions}\label{ss:partitions}

Let $m$ be a positive integer. A sequence $\lambda=(\lambda_1,\ldots,\lambda_k)$ of positive integers is called a {\bf partition} of $m$ of length $k$, written as $\lambda\vdash m$, if
$$\lambda_1+\cdots+\lambda_k=m,\qquad  \lambda_1\ge\lambda_2\ge\cdots\ge\lambda_k.$$
By convention, the empty partition $\varnothing$ is the unique partition of $0$ and has length zero.

Throughout, we draw Young diagrams in the French convention, with the longest row at the bottom and the rows numbered from bottom to top.
We equip $\cald=\Z_{\ge 1}^2$ with the coordinatewise partial order
$$(i,j)\preceq(h,p)\quad\Longleftrightarrow\quad i\le h,\ j\le p.$$
The Young diagram of $\lambda$ is
$$D_\lambda:=\{(i,j)\in\cald\mid 1\le j\le k,\ 1\le i\le\lambda_j\},$$
where $(i,j)$ denotes the cell in row $j$ and column $i$. 
By the definition of a partition, if $a,b\in\cald$, $a\preceq b$ and $b\in D_\lambda$, then $a\in D_\lambda$. Thus $D_\lambda$ is a lower order ideal of the poset $\cald$ and hence is order-convex.
In particular, the empty partition corresponds to the empty diagram $D_{\varnothing}=\varnothing$.

We now consider fillings of Young diagrams subject to the following monotonicity conditions along rows and columns.

\begin{definition}\label{def:ssytcone}
Let $m\ge 0$ and $\lambda\vdash m$.
A {\bf semistandard Young tableau} of shape $\lambda$ is a map $T\colon D_\lambda\to\Z_{\ge 1}$ whose entries increase weakly from left to right along each row and strictly from bottom to top along each column. Explicitly,
\begin{align*}
T(i,j)\le T(i+1,j) &\quad \bigl((i,j),(i+1,j)\in D_\lambda\bigr),\\
    T(i,j)<T(i,j+1) &\quad \bigl((i,j),(i,j+1)\in D_\lambda\bigr).
\end{align*}
We denote the set of all such tableaux by $\ssyt(\lambda)$. A tableau $T\in\ssyt(\lambda)$ is called a {\bf standard Young tableau} of shape $\lambda$ if $T(D_\lambda)=[m]$.
In particular, $\ssyt(\varnothing)$ consists of the unique empty map, called the empty tableau.

In $\R^{D_\lambda}\subseteq\R^\cald$, we denote the {\bf Young cone} associated with $\lambda$ by
\begin{align*}
T_\lambda:=\left\{t\in\R_{\ge 0}^{D_\lambda}\;\middle|\;
\begin{aligned}
    t_{i,j}&\le t_{i+1,j} &&\bigl((i,j),(i+1,j)\in D_\lambda\bigr),\\
    t_{i,j}&<t_{i,j+1}    &&\bigl((i,j),(i,j+1)\in D_\lambda\bigr)
\end{aligned}\right\}.
\end{align*}
In particular, the empty partition corresponds to the trivial cone $T_{\varnothing}=\{0\}$. It follows immediately that $\ssyt(\lambda)=T_\lambda\cap\Z_{\ge 1}^{D_\lambda}$.
\end{definition}

\begin{definition}\label{def:schurseries}
Let $m\ge 0$ and $\lambda\vdash m$. We define the Schur function $s_\lambda$ in infinitely many variables by
$$s_\lambda(\bfx):=\sum_{T\in\ssyt(\lambda)} \prod_{(i,j)\in D_\lambda}x_{T(i,j)}  =\frakf_m(T_\lambda).$$
In particular, $s_{\varnothing}(\bfx)=\frakf_0(T_{\varnothing})=1$.
\end{definition}

\section{The shuffle product}\label{s:Shuffleproducte}
\subsection{Locality words}\label{ss:localitywords}

Let $\cala$ be an alphabet, and let $W\cala$ denote the set of all finite words on $\cala$, including the empty word $1$. We write $x_a$ for an occurrence of the letter $a\in\cala$ in a word. We denote the length of a word $w$ by $|w|$. Thus $|w|=n$ for $w=x_{a_1}\cdots x_{a_n}$, and we set $|1|=0$.

The classical shuffle product $\shap$ on $\Q W\cala$ is the unique bilinear product satisfying the recursion
\begin{equation}\label{eq:shufflerecursion}
\begin{aligned}
1\,\shap\,w & = w\,\shap\,1 = w,\\
x_aw\,\shap\,x_bu & = x_a(w\,\shap\,x_bu)+x_b(x_aw\,\shap\,u)
\end{aligned}
\end{equation}
for all $a,b\in\cala$ and $w,u\in W\cala$ (see \cite[Section 1]{Hoffman2000}).
For each integer $n\ge 0$, let $W_n\cala:=\{w\in W\cala\mid |w|=n\}$. Then
$$\Q W\cala=\bigoplus_{n\ge 0}\Q W_n\cala, \qquad  \Q W_0\cala=\Q\cdot 1.$$
If $w\in W_m\cala$ and $u\in W_n\cala$, every word occurring in $w\,\shap\,u$ has length $m+n$. Hence
$$(\Q W_m\cala)\,\shap\,(\Q W_n\cala)\subseteq\Q W_{m+n}\cala.$$
Thus $(\Q W\cala,\shap)$ is a commutative $\Q$-algebra with a connected grading by word length and with the empty word $1$ as its unit.

\begin{definition}
A nonempty word $w=x_{a_1}\cdots x_{a_m}\in W\cala$ is a {\bf locality word} if $a_1,\ldots,a_m$ are pairwise distinct. Its support is $\rmsupp(w):=\{a_1,\ldots,a_m\}$. We consider the empty word $1$ as a locality word and set $\rmsupp(1)=\varnothing$.
\end{definition}

Let $L\cala$ denote the set of all locality words.
The {\bf restriction} $w|_I$ of $w\in L\cala$ to $I\subseteq\cala$ retains, in their original order, just the letters $x_a$ with $a\in I$.  In particular, $w|_{\varnothing}=1$.
We define a locality relation on $L\cala$ by
$$u\, \top\, v\quad\Longleftrightarrow \quad  \rmsupp(u)\cap\rmsupp(v)=\varnothing.$$
For $f=\sum_u c_u u\in\Q L\cala$ written in the basis $L\cala$, set
$$\rmsupp(f):=\bigcup_{c_u\ne 0}\rmsupp(u), \qquad  \rmsupp(0)=\varnothing.$$
Extending the locality  relation to $\Q L\cala$ via basis expansions as in Section~\ref{ss:algloc}, we obtain
$$f\, \top\, g\quad\Longleftrightarrow  \quad \rmsupp(f)\cap\rmsupp(g)=\varnothing \qquad  (f,g\in\Q L\cala).$$

For $n\ge 0$, let $L_n\cala:=L\cala\cap W_n\cala$. Then
$$\Q L\cala=\bigoplus_{n\ge 0}\Q L_n\cala,  \qquad  \Q L_0\cala=\Q\cdot 1.$$
If $w\in L_m\cala$ and $u\in L_n\cala$ are independent, every word $t$ occurring in $w\,\shap\,u$ satisfies
$$\rmsupp(t)=\rmsupp(w)\sqcup\rmsupp(u), \qquad  |t|=m+n=|\rmsupp(t)|.$$
It follows that $w\,\shap\,u\in\Q L_{m+n}\cala$.
Now let $f,g,h\in\Q L\cala$ be pairwise independent. The preceding observation gives $$\rmsupp(f\,\shap\,g)\subseteq\rmsupp(f)\sqcup\rmsupp(g).$$
Since $h$ is independent of both $f$ and $g$, we have $(f\,\shap\,g)\, \top\, h$. This proves stability of polar subsets under the product. Locality bilinearity, commutativity, and locality associativity follow from the corresponding properties of the original shuffle product. Since $\rmsupp(1)=\varnothing$, the empty word is independent of every $f\in\Q L\cala$. Moreover, 
$$1\,\shap\,f=f\,\shap\,1=f,$$
so $1$ is the unit.
Thus $(\Q L\cala,\top,\shap)$ is a locality commutative algebra with a connected grading by word length.

Given an alphabet $\cala$, form the labelled alphabet $\cala L:=\cala\times\Z_{\ge 1}$ and write $x_a^i$ for the labelled letter $(a,i)$. Let $W\cala L$ denote the set of all finite words on $\cala L$, including the empty word $1$. Applying the recursion \eqref{eq:shufflerecursion} to $\cala L$ gives the shuffle algebra $(\Q W\cala L,\shap)$.

\begin{definition}
A nonempty word $w=x_{a_1}^{j_1}\cdots x_{a_m}^{j_m}\in W\cala L$ is a {\bf double locality word} if its lower indices $a_1,\ldots,a_m$ are pairwise distinct and its upper indices $j_1,\ldots,j_m$ are also pairwise distinct. Its lower and upper supports are, respectively,
$$\rmsuppl(w):=\{a_1,\ldots,a_m\},\qquad \rmsuppu(w):=\{j_1,\ldots,j_m\}.$$
Its underlying word is $\underline{w}:=x_{a_1}\cdots x_{a_m}$.
We include the empty word $1$ among the double locality words and set $\underline{1}=1$ and $\rmsuppl(1)=\rmsuppu(1)=\varnothing$.
\end{definition}

Let $L\cala L$ denote the set of all double locality words. For $u,v\in L\cala L$, define independence by
$$u\, \top\, v\quad\Longleftrightarrow\quad  \rmsuppl(u)\cap\rmsuppl(v)=\varnothing
  \quad\text{and}\quad  \rmsuppu(u)\cap\rmsuppu(v)=\varnothing,$$
and extend this relation to $\Q L\cala L$ via basis expansions.
By the same argument as for locality words, restricting the shuffle product to independent pairs in $\Q L\cala L$ makes $(\Q L\cala L,\top,\shap)$ a locality commutative algebra with a connected grading by word length and with the empty word $1$ as its unit.

\subsection{The shuffle product on words with relations}\label{ss:RationShuffle}

\begin{definition}
Let $\cala$ be an alphabet and let $\calr=\{{<},{\le}\}$ be the set of relation symbols.
A {\bf locality word with relations} is an expression
$$w=x_{a_1}R_1x_{a_2}\cdots R_{k-1}x_{a_k},$$
where $k\ge 1$, the underlying word $\underline{w}:=x_{a_1}\cdots x_{a_k}$ belongs to $L\cala$, and $R_s\in\calr$ for $1\le s<k$. A word of length $k=1$ carries no relation.
We record the strict inequalities by the set
$$D(w):=\{s\in[k-1]\mid R_s={<}\}$$
of their positions.
By convention, the empty word $1$ is also a locality word with relations. In this case, $\underline{1}=1$ and $D(1)=\varnothing$.
\end{definition}

We refer to locality words with relations simply as {\bf words with relations}.
The length and support of such a word are those of its underlying word.
Let $\calr\cala$ denote the set of all words with relations. For $u,v\in\calr\cala$, define
$$u\, \top\, v  \quad \Longleftrightarrow\quad \underline{u}\, \top\, \underline{v}  \quad \Longleftrightarrow\quad \rmsupp(u)\cap\rmsupp(v)=\varnothing.$$
We extend this locality relation linearly from the basis $\calr\cala$ to $\Q\calr\cala$.

For distinct positive integers $p,q$, set
$$R(p,q):=
\begin{cases}
{\le}, & p<q,\\
{<},   & p>q.
\end{cases}$$
Define the linear map $\Phi\colon\Q L\cala L\to\Q\calr\cala$ by $\Phi(1)=1$ and
$$\Phi(x_{a_1}^{j_1}\cdots x_{a_k}^{j_k})  =x_{a_1}R(j_1,j_2)x_{a_2}\cdots R(j_{k-1},j_k)x_{a_k}.$$
For every nonempty double locality word $u=x_{a_1}^{j_1}\cdots x_{a_k}^{j_k}$, we have
\begin{equation}\label{eq:phiprop}
\underline{\Phi(u)}=\underline{u},\qquad  D(\Phi(u))=\{s\in[k-1]\mid j_s>j_{s+1}\}.
\end{equation}
A {\bf lift} of $w\in\calr\cala$ is a double locality word $\widetilde w$ such that $\Phi(\widetilde w)=w$.

\begin{lemma}\label{lem:orderedlifts}
Let $w_1,\ldots,w_r\in\calr\cala$ be pairwise independent.
There exist pairwise independent lifts $\widetilde w_1,\ldots,\widetilde w_r\in L\cala L$ of $w_1,\ldots,w_r$, respectively, such that for any $1\le i<j\le r$, $p\in\rmsuppu(\widetilde w_i)$, and $q\in\rmsuppu(\widetilde w_j)$, we have
$$p<q.$$
We call such a tuple $(\widetilde w_1,\ldots,\widetilde w_r)$ an {\bf ordered lift} of $(w_1,\ldots,w_r)$.
\end{lemma}

\begin{proof}
Let $w\in\calr\cala$ be nonempty. Set $k=|w|$ and write
$$(\alpha_1,\ldots,\alpha_s)=\comp_k(D(w)).$$
Divide $\underline w$ into consecutive blocks of lengths $\alpha_1,\ldots,\alpha_s$.
For $1\le t\le s$, assign the upper indices
$$1+\sum_{h=t+1}^{s}\alpha_h,\quad 2+\sum_{h=t+1}^{s}\alpha_h,\quad \ldots,\quad \sum_{h=t}^{s}\alpha_h$$
in increasing order to the letters of the $t$th block from the left.
Denote the resulting double locality word by $\widehat w$, and set $\widehat{1}=1$.
By construction,
$$\Phi(\widehat w)=w,  \qquad  \rmsuppl(\widehat w)=\rmsupp(w), \qquad  \rmsuppu(\widehat w)=[|w|].$$

For each $i$, add $\sum_{\ell<i}|w_\ell|$ to every upper index of $\widehat w_i$ to obtain $\widetilde w_i$.
Then $\Phi(\widetilde w_i)=w_i$, $\rmsuppl(\widetilde w_i)=\rmsupp(w_i)$, and
$$\rmsuppu(\widetilde w_i)=  \left\{p\in\Z_{\ge 1}\ \middle|\ \sum_{\ell<i}|w_\ell|<p\le\sum_{\ell\le i}|w_\ell|\right\}  \qquad(1\le i\le r).$$
These intervals have the required order, and the lower supports are pairwise disjoint by hypothesis.
\end{proof}

\begin{remark}
The same construction gives an ordered lift of any sequence of pairwise independent elements of $\Q\calr\cala$.
\end{remark}

\begin{example}\label{ex:lift}
Let $a,b,c,d,e\in\cala$ be pairwise distinct and set
$$w_1=x_a\le x_b<x_c,\qquad w_2=x_d\le x_e.$$
An ordered lift need not be unique. For example, any choice of
$$\widetilde w_1\in\{x_a^2x_b^3x_c^1,\ x_a^1x_b^3x_c^2\},\qquad  \widetilde w_2\in\{x_d^4x_e^5,\ x_d^6x_e^9\}$$
gives an ordered lift $(\widetilde w_1,\widetilde w_2)$ of $(w_1,w_2)$.
\end{example}

We use $\Phi$ to define a locality product on $\Q\calr\cala$.

\begin{definition}\label{def:relationshuffle}
For independent $w_1,w_2\in\calr\cala$, choose an ordered lift $(\widetilde w_1,\widetilde w_2)$ of $(w_1,w_2)$ and set
$$w_1\,\shap_{\calr}\,w_2:=\Phi(\widetilde w_1\,\shap\,\widetilde w_2).$$
Extend this product bilinearly to all independent pairs in $\Q\calr\cala$.
\end{definition}

\begin{prop}\label{prop:relationshuffle}
The product $\shap_{\calr}$ is well defined and makes $(\Q\calr\cala,\top,\shap_{\calr})$ a locality algebra with a connected grading by word length and with the empty word $1$ as its unit.
\end{prop}

\begin{proof}
First, for every $w\in\calr\cala$ and every lift $\widetilde w$ of $w$,
$$1\,\shap_{\calr}\,w=\Phi(1\,\shap\,\widetilde w)=w =\Phi(\widetilde w\,\shap\,1)=w\,\shap_{\calr}\,1.$$

Let $w_1,w_2\in\calr\cala$ be independent nonempty words. Write
$$w_i=x_{a_{i,1}}R_{i,1}x_{a_{i,2}}\cdots R_{i,k_i-1}x_{a_{i,k_i}}, \qquad k_i=|w_i|\quad(i=1,2).$$
By Lemma~\ref{lem:orderedlifts}, we may choose an ordered lift $(\widetilde w_1,\widetilde w_2)$.
Each shuffle occurs once in the expansion of $\widetilde w_1\,\shap\,\widetilde w_2$.
If $x_{a_{i,s}}^p$ and $x_{a_{j,t}}^q$ are consecutive letters in one of these shuffles, then $\Phi$ inserts the relation
\begin{equation}\label{eq:shufflerelation}
R(p,q)=
\begin{cases}
R_{i,s}, & i=j\quad(t=s+1),\\
{\le},   & (i,j)=(1,2),\\
{<},     & (i,j)=(2,1).
\end{cases}
\end{equation}
Thus the resulting words with relations and their coefficients are independent of the choice of ordered lift.
Hence $\shap_{\calr}$ is well defined on independent pairs of basis words.
Expansion in the basis gives a unique extension to a locality bilinear operation on $\Q\calr\cala$.
Since $1$ is independent of every element, the first identity
shows that $1$ is the unit.

For independent basis words $u,v\in\calr\cala$, every word $t$ occurring in $u\,\shap_{\calr}\,v$ satisfies
\begin{equation}\label{eq:rshufflelength}
\rmsupp(t)=\rmsupp(u)\sqcup\rmsupp(v),\qquad |t|=|u|+|v|.
\end{equation}
It follows that $(w_1\,\shap_{\calr}\,w_2)\, \top\, w_3$ whenever $w_1,w_2,w_3\in\calr\cala$ are pairwise independent.
By Lemma~\ref{lem:orderedlifts}, fix an ordered lift $(\widetilde w_1,\widetilde w_2,\widetilde w_3)$.
For each word $\widetilde t$ occurring in $\widetilde w_1\,\shap\,\widetilde w_2$, the pair $(\widetilde t,\widetilde w_3)$ is an ordered lift of $(\Phi(\widetilde t),w_3)$.
Likewise, $(\widetilde w_1,\widetilde t)$ is an ordered lift of $(w_1,\Phi(\widetilde t))$ for each $\widetilde t$ occurring in $\widetilde w_2\,\shap\,\widetilde w_3$.
By the definition of the product, locality bilinearity, and associativity of the classical shuffle product, we obtain
\begin{align*}
(w_1\,\shap_{\calr}\,w_2)\,\shap_{\calr}\,w_3
&=\Phi\bigl((\widetilde w_1\,\shap\,\widetilde w_2)\,\shap\,\widetilde w_3\bigr)\\
&=\Phi\bigl(\widetilde w_1\,\shap\,(\widetilde w_2\,\shap\,\widetilde w_3)\bigr)\\
&=w_1\,\shap_{\calr}\,(w_2\,\shap_{\calr}\,w_3).
\end{align*}
Expanding in the basis and applying locality bilinearity gives stability of polar subsets and locality associativity for all pairwise independent elements of $\Q\calr\cala$.
Finally, \eqref{eq:rshufflelength} gives the grading by word length. Its degree-zero component is $\Q\cdot 1$, so the grading is connected.
\end{proof}

\begin{remark}
Suppose that $|\cala|\ge 2$ and choose distinct $a,b\in\cala$. Then
\begin{align*}
x_a\,\shap_{\calr}\,x_b & =\Phi(x_a^1\,\shap\,x_b^2) =(x_a\le x_b)+(x_b<x_a),\\
x_b\,\shap_{\calr}\,x_a & =\Phi(x_b^1\,\shap\,x_a^2)  =(x_b\le x_a)+(x_a<x_b).
\end{align*}
Thus $\shap_{\calr}$ is noncommutative. Moreover, commutativity of the shuffle product gives
$$\Phi(x_a^2\,\shap\,x_b^1)=\Phi(x_b^1\,\shap\,x_a^2)=x_b\shap _\calr x_a \ne x_a\shap _\calr x_b=\Phi(x_a^2)\,\shap_{\calr}\,\Phi(x_b^1).$$
The displayed inequality shows that $\Phi$ fails to be a locality algebra homomorphism, since the product $\shap_{\calr}$ uses ordered lifts.
\end{remark}

Definition \ref{def:relationshuffle} yields a recursion for $\shap_{\calr}$ on the total length of the two input words.
For every $w\in\calr\cala$, the initial conditions are $1\,\shap_{\calr}\,w=w\,\shap_{\calr}\,1=w$.
Now let $u,v\in\calr\cala$ be independent nonempty words, 
$$u=x_{i_1}R_1x_{i_2}\cdots R_{m-1}x_{i_m}, \qquad  v=x_{j_1}S_1x_{j_2}\cdots S_{n-1}x_{j_n}.$$
Let $u'=x_{i_2}R_2\cdots R_{m-1}x_{i_m}$ and $v'=x_{j_2}S_2\cdots S_{n-1}x_{j_n}$ denote their tails, with the convention that the tail of a single letter is $1$.
Grouping terms by their first letter, write
\begin{align*}
u'\,\shap_{\calr}\,v & = \sum_a x_{i_2}\eta_a+\sum_b x_{j_1}\theta_b,\\
u\,\shap_{\calr}\,v' & = \sum_c x_{i_1}\xi_c+\sum_d x_{j_2}\zeta_d.
\end{align*}
Each of $\eta_a,\theta_b,\xi_c,\zeta_d$ is either empty or a formal suffix of the form $T_1x_{b_1}\cdots T_{m+n-2}x_{b_{m+n-2}}$, with $T_s\in\calr$ and $b_s\in\cala$.
If $m=1$, the sum over $a$ is absent and the sum over $b$ consists only of $v$.
If $n=1$, the sum over $d$ is absent and the sum over $c$ consists only of $u$.
Then
\begin{equation}\label{eq:rshufflerecursion}
\begin{aligned}
u\,\shap_{\calr}\,v  =\sum_a (x_{i_1}R_1x_{i_2}\eta_a)+\sum_b (x_{i_1}\le x_{j_1}\theta_b)+\sum_c (x_{j_1}<x_{i_1}\xi_c)+\sum_d (x_{j_1}S_1x_{j_2}\zeta_d).
\end{aligned}
\end{equation}
The two products used on the right have total input length $m+n-1$, so the recursion uniquely determines $u\,\shap_{\calr}\,v$.

To verify \eqref{eq:rshufflerecursion}, choose an ordered lift of $(u,v)$ and group the shuffles according to whether the first letter comes from the lift of $u$ or that of $v$.
Deleting this letter from the corresponding lift gives an ordered lift of $(u',v)$ or $(u,v')$, respectively.
By \eqref{eq:shufflerelation}, the relation between the first two letters in each shuffle is precisely the one prescribed by the recursion. Thus \eqref{eq:rshufflerecursion} agrees with Definition \ref{def:relationshuffle}.

\begin{example}
For $w_1,w_2$ in Example~\ref{ex:lift}, take $\widetilde w_1=x_a^2x_b^3x_c^1$ and $\widetilde w_2=x_d^4x_e^5$.
Their classical shuffle product is the sum of the $\binom{5}{2}=10$ interleavings that preserve the order of the letters in each word. Explicitly,
\begin{align*}
x_a^2x_b^3x_c^1\,\shap\,x_d^4x_e^5
&=x_a^2x_b^3x_c^1x_d^4x_e^5+x_a^2x_b^3x_d^4x_c^1x_e^5+x_a^2x_b^3x_d^4x_e^5x_c^1+x_a^2x_d^4x_b^3x_c^1x_e^5\\
&\quad+x_a^2x_d^4x_b^3x_e^5x_c^1+x_a^2x_d^4x_e^5x_b^3x_c^1+x_d^4x_a^2x_b^3x_c^1x_e^5+x_d^4x_a^2x_b^3x_e^5x_c^1\\
&\quad+x_d^4x_a^2x_e^5x_b^3x_c^1+x_d^4x_e^5x_a^2x_b^3x_c^1.
\end{align*}
Applying $\Phi$ gives
\begin{align*}
&w_1\,\shap_{\calr}\,w_2=\Phi(\widetilde w_1\,\shap\,\widetilde w_2)\\
 &=(x_a\le x_b<x_c\le x_d\le x_e)+(x_a\le x_b\le x_d<x_c\le x_e)+(x_a\le x_b\le x_d\le x_e<x_c)\\
 &\quad+(x_a\le x_d<x_b<x_c\le x_e)+(x_a\le x_d<x_b\le x_e<x_c)+(x_a\le x_d\le x_e<x_b<x_c)\\
 &\quad+(x_d<x_a\le x_b<x_c\le x_e)+(x_d<x_a\le x_b\le x_e<x_c)+(x_d<x_a\le x_e<x_b<x_c)\\
 &\quad+(x_d\le x_e<x_a\le x_b<x_c).
\end{align*}
\end{example}

\subsection{Subdivisions of partially open Chen cones}\label{ss:chenconedecomposition}

The correspondence between words with relations and partially open Chen cones in $\R^\cala$ gives a geometric interpretation of the locality shuffle product $\shap_{\calr}$ on $\Q\calr\cala$. For two independent words, the terms in their product describe a particular subdivision of the Minkowski sum of the corresponding cones into disjoint partially open Chen cones.

Let $w=x_{a_1}R_1x_{a_2}\cdots R_{k-1}x_{a_k}\in\calr\cala$ be a nonempty word. Define the partially open Chen cone associated with $w$ by
\begin{equation}\label{eq:chenconeword}
C(w):=
\left\{t\in\R^\cala_{\ge 0}\;\middle|\;
\begin{aligned}
t_{a_s}&\mathrel{R_s}t_{a_{s+1}} &&(1\le s<k),\\
t_j&=0 &&(j\notin\rmsupp(w))
\end{aligned}
\right\}.
\end{equation}
Its closure is the closed Chen cone
$$\overline{C(w)}=\sum_{s=1}^{k}\R_{\ge 0}\bigl(e_{a_s}+\cdots+e_{a_k}\bigr),$$
and its support space is given by
\begin{equation}\label{eq:suppcone}
\rmsupp(C(w)):=\operatorname{span}_{\R}\bigl(\overline{C(w)}\bigr)=\bigoplus_{s=1}^{k}\R e_{a_s}.
\end{equation}
For the empty word, we set $C(1):=\{0\}$. The assignment $w\mapsto C(w)$ is then a bijection from $\calr\cala$ to $\calc\cala$ and extends linearly to an isomorphism of $\Q$-vector spaces
$$C\colon\Q\calr\cala\longrightarrow\Q\calc\cala,\qquad w\longmapsto C(w).$$
Since $|\rmsupp(w)|=|w|$,  \eqref{eq:chenconeword} and \eqref{eq:coneshomo} together with Definition \ref{def:quasisymmetricfunc} give
\begin{equation}\label{eq:chen-fundamental}
\frakf_{|w|}(C(w))=F_{\comp_{|w|}(D(w))}(\bfx) \qquad (w\in\calr\cala).
\end{equation}

For $C_1,C_2\in\calc\cala$, let $C_1\times C_2$ denote their Minkowski sum in $\R^\cala$. Thus
$$C_1\times C_2:=\{v_1+v_2\mid v_1\in C_1,\ v_2\in C_2\}.$$
One limitation of the unrestricted operation is that every basis cone is idempotent: $C\times C=C$ for all $C\in\calc\cala$. Restricting the operation to suitable pairs is one motivation for the locality structures introduced by Clavier, Guo, Paycha, and Zhang \cite[Sections~2--3]{CGPZ2019}.

We use the support spaces to define a locality relation on $\calc\cala$ by
$$C_1\, \top\, C_2 \quad \Longleftrightarrow \quad \rmsupp(C_1)\cap\rmsupp(C_2)=\{0\},$$
and extend this relation linearly from the basis $\calc\cala$ to $\Q\calc\cala$. By \eqref{eq:suppcone},
$$C(w_1)\, \top\, C(w_2) \quad \Longleftrightarrow \quad \rmsupp(w_1)\cap\rmsupp(w_2)=\varnothing \quad \Longleftrightarrow \quad w_1\, \top\, w_2.$$
Thus $C\colon\Q\calr\cala\longrightarrow\Q\calc\cala$ is an isomorphism of locality vector spaces.

If $C_1,C_2\in\calc\cala$ are independent and both are nontrivial, then $C_1\times C_2$ lies outside $\calc\cala$. It does, however, admit a subdivision into finitely many disjoint partially open Chen cones.

\begin{example}
The Minkowski sum of two independent one-dimensional Chen cones admits the following two subdivisions into disjoint cones.
\begin{align*}
C(x_1)\times C(x_2) & =C(x_1\le x_2)\sqcup C(x_2<x_1)\\
 & =C(x_2\le x_1)\sqcup C(x_1<x_2).
\end{align*}
The two subdivisions assign the diagonal differently and hence give different formal sums in $\Q\calc\cala$.
\end{example}

For each ordered pair $(C(u),C(v))$ of independent cones, we now specify a disjoint subdivision of $C(u)\times C(v)$.
If one of the words is empty, say $u=1$, then $C(1)=\{0\}$ gives
$$C(1)\times C(v)=C(v)\times C(1)=C(v).$$

Suppose henceforth that $u$ and $v$ are nonempty, 
$$u=x_{i_1}R_1x_{i_2}\cdots R_{m-1}x_{i_m}, \qquad v=x_{j_1}S_1x_{j_2}\cdots S_{n-1}x_{j_n}.$$
Since $u\, \top\, v$, their supports are disjoint. Set $I=\rmsupp(u)\sqcup\rmsupp(v)$. By the definition of the Minkowski sum,
$$D:=C(u)\times C(v)= \left\{z\in\R_{\ge 0}^{I}\;\middle|\; z_{i_1}R_1z_{i_2}\cdots R_{m-1}z_{i_m}, z_{j_1}S_1z_{j_2}\cdots S_{n-1}z_{j_n}\right\}.$$

We first describe a single subdivision step. Let $1\le p\le m$ and $1\le q\le n$, and let $\Gamma$ be a chain of relations whose sequence of coordinates is a shuffle of $(z_{i_1},\ldots,z_{i_{p-1}})$ and $(z_{j_1},\ldots,z_{j_{q-1}})$. The first sequence is empty if $p=1$, and the second is empty if $q=1$. Appending each of the two remaining tails to the common prefix $\Gamma$ gives the region
$$D'=\left\{z\in\R_{\ge 0}^{I}\;\middle|\; \Gamma\mathrel{R'}z_{i_p}\mathrel{R_p}\cdots\mathrel{R_{m-1}}z_{i_m}, \Gamma\mathrel{R''}z_{j_q}\mathrel{S_q}\cdots\mathrel{S_{n-1}}z_{j_n}\right\}.$$
The two remaining chains begin with $z_{i_p}$ and $z_{j_q}$, respectively. If $\Gamma$ is nonempty, its last coordinate determines the connecting relations by
\begin{align*}
(R',R'')=
\begin{cases}
(R_{p-1},{\le}), & \text{if $\Gamma$ ends in $z_{i_{p-1}}$,}\\
({<},S_{q-1}),   & \text{if $\Gamma$ ends in $z_{j_{q-1}}$.}
\end{cases}
\end{align*}
If $\Gamma$ is empty, we omit both the prefix and the connecting relations $R',R''$. Comparing $z_{i_p}$ and $z_{j_q}$ gives the disjoint subdivision
\begin{equation}\label{eq:cone-bullet-recursion}
\begin{aligned}
D' & =\{z\in D'\mid z_{i_p}\le z_{j_q}\}\sqcup\{z\in D'\mid z_{j_q}<z_{i_p}\}\\
   & =\left\{z\in\R_{\ge 0}^{I}\;\middle|\; \Gamma\mathrel{R'}z_{i_p}\mathrel{R_p}\cdots\mathrel{R_{m-1}}z_{i_m}, \Gamma\mathrel{R'}z_{i_p}\le z_{j_q}\mathrel{S_q}\cdots\mathrel{S_{n-1}}z_{j_n}\right\}\\
   &\qquad\sqcup \left\{z\in\R_{\ge 0}^{I}\;\middle|\; \Gamma\mathrel{R''}z_{j_q}<z_{i_p}\mathrel{R_p}\cdots\mathrel{R_{m-1}}z_{i_m},\Gamma\mathrel{R''}z_{j_q}\mathrel{S_q}\cdots\mathrel{S_{n-1}}z_{j_n} \right\}.
\end{aligned}
\end{equation}
In the first region the new prefix is $\Gamma\mathrel{R'}z_{i_p}$. If $p<m$, we continue with $(p+1,q)$, and if $p=m$, the region is terminal. In the second region the new prefix is $\Gamma\mathrel{R''}z_{j_q}$. If $q<n$, we continue with $(p,q+1)$, and if $q=n$, the region is terminal. By \eqref{eq:cone-bullet-recursion}, the respective terminal regions are
\begin{align*}
\{z\in D'\mid z_{i_m}\le z_{j_q}\} & =\bigl\{z\in\R_{\ge 0}^{I}\mid \Gamma\mathrel{R'}z_{i_m}\le z_{j_q}\mathrel{S_q}\cdots\mathrel{S_{n-1}}z_{j_n}\bigr\}  \quad (p=m),\\
\{z\in D'\mid z_{j_n}<z_{i_p}\} & =\bigl\{z\in\R_{\ge 0}^{I}\mid \Gamma\mathrel{R''}z_{j_n}<z_{i_p}\mathrel{R_p}\cdots\mathrel{R_{m-1}}z_{i_m}\bigr\}  \quad (q=n).
\end{align*}
By \eqref{eq:chenconeword}, each terminal region is a partially open Chen cone.

Start with $p=q=1$, so that $\Gamma$ is empty and $D'=D$, and apply the subdivision rule recursively. Each comparison increases the prefix length $p+q-2$ by one. Thus every branch terminates after at most $m+n-1$ comparisons. Writing $\Lambda$ for the set of terminal regions, we obtain
$$C(u)\times C(v)=\bigsqcup_{D'\in\Lambda}D'.$$
Define the product of $C(u)$ and $C(v)$ to be the formal sum
$$C(u)\bullet C(v):=\sum_{D'\in\Lambda}D'.$$
In particular, $C(1)\bullet C(v)=C(v)\bullet C(1)=C(v)$. We extend $\bullet$ by bilinearity to independent pairs in $\Q\calc\cala$.

\begin{prop}\label{prop:RtoC}
The triple $(\Q\calc\cala,\top,\bullet)$ is a unital associative locality algebra, and the map
$$C\colon(\Q\calr\cala,\top,\shap_{\calr})\longrightarrow(\Q\calc\cala,\top,\bullet)$$
is an isomorphism of unital locality algebras.
\end{prop}

\begin{proof}
Let $u,v\in\calr\cala$ be independent. By the subdivision rule \eqref{eq:cone-bullet-recursion}, each pair of adjacent coordinates in the chain defining a terminal region satisfies one of the four relations
$$z_{i_p}\mathrel{R_p}z_{i_{p+1}},\qquad z_{i_p}\le z_{j_q},\qquad z_{j_q}<z_{i_p},\qquad z_{j_q}\mathrel{S_q}z_{j_{q+1}}.$$
These correspond, in order, to the four groups of terms on the right-hand side of \eqref{eq:rshufflerecursion}. Taking the empty-word case as the base case, induction on $|u|+|v|$ gives a bijection $w\mapsto C(w)$ from the basis words occurring in $u\,\shap_{\calr}\,v$ to the terminal regions. Since $u\, \top\, v$, distinct shuffles give distinct underlying words, so each basis word occurs with coefficient $1$. Thus
$$C(u)\bullet C(v)=C(u\,\shap_{\calr}\,v).$$
By bilinearity, the isomorphism $C$ of locality vector spaces preserves the product. Since $C(1)=\{0\}$ is the unit for $\bullet$, the result follows from Proposition \ref{prop:relationshuffle}.
\end{proof}

\section{Expansions of Schur functions}\label{sec:schurtoF}

Let $(\cala,\preceq)$ be a partially ordered alphabet. We retain the notation of Section \ref{s:Shuffleproducte} and write $a\prec b$ if $a\preceq b$ and $a\ne b$.

\subsection{The ordered shuffle product}\label{ss:oshuffleproduct}

\begin{definition}\label{def:orderedword}
A nonempty locality word $u=x_{a_1}\cdots x_{a_m}\in L\cala$ is an {\bf ordered word} if, for all $1\le s<t\le m$ such that $a_s$ and $a_t$ are comparable, we have $a_s\preceq a_t$. We include the empty word $1$ among the ordered words and denote the set of all ordered words by $L_\preceq\cala$.
\end{definition}

The subset $L_\preceq\cala$ inherits its locality relation from $L\cala$. By the convention of Section \ref{ss:algloc}, $(\Q L_\preceq\cala,\top)$ is a locality subspace of $(\Q L\cala,\top)$.
Let $C_\preceq\cala:=L\cala\setminus L_\preceq\cala$ be the complement. We then have the direct sum decomposition
$$\Q L\cala=\Q L_\preceq\cala\oplus\Q C_\preceq\cala.$$

\begin{lemma}\label{lem:nonoshuffleideal}
The subspace $\Q C_\preceq\cala$ is a two-sided locality ideal of $(\Q L\cala,\top,\shap)$.
\end{lemma}

\begin{proof}
Let $u\in C_\preceq\cala$ and $v\in L\cala$ be independent. Every basis word $w$ occurring in $u\,\shap\,v$ or $v\,\shap\,u$ satisfies $w|_{\rmsupp(u)}=u$. By Definition \ref{def:orderedword}, every restriction of an ordered word is ordered. Since $u\in C_\preceq\cala$, it follows that $w\in C_\preceq\cala$. The claim now follows by locality bilinearity.
\end{proof}

We now present a general method for constructing a class of locality algebras.

\begin{lemma}\label{prop:oderprojection}
Let $(E,\top)$ be a locality set and extend $\top$ to $\Q E$ by basis expansion. Suppose that $(\Q E,\top,\diamond)$ is a connected graded locality algebra, and let $E_0\subseteq E$ contain the unit $1$. Let
$$P\colon\Q E\to\Q E_0$$
be the projection that retains precisely the basis terms indexed by $E_0$.
If $P$ preserves the grading and $\ker P$ is a two-sided locality ideal, then the product
$$f\mathbin{\bar\diamond}g:=P(f\diamond g)  \qquad(f,g\in\Q E_0,\ f\, \top\, g)$$
makes $(\Q E_0,\top,\bar\diamond)$ a connected graded locality algebra with unit $1$. If $\diamond$ is commutative, then so is $\bar\diamond$.
\end{lemma}

\begin{proof}
By the convention of Section \ref{ss:algloc}, $\Q E_0$ is a locality subspace of $\Q E$. Both $P$ and $\mathrm{id}-P$ act by deleting basis terms. Hence, if $f\, \top\, g$, then $P(f)$ and $f-P(f)$ are each independent of $g$. Since $f-P(f)$ and $g-P(g)$ belong to the two-sided locality ideal $\ker P$, we obtain
\begin{equation}\label{eq:Pproperty}
P\bigl(P(f)\diamond g\bigr)=P(f\diamond g)=P\bigl(f\diamond P(g)\bigr).
\end{equation}
Now let $f,g,h\in\Q E_0$ be pairwise independent. Then $f\diamond g$ is independent of $h$, and so is $P(f\diamond g)$.  By \eqref{eq:Pproperty} and locality associativity of $\diamond$,
$$(f\mathbin{\bar\diamond}g)\mathbin{\bar\diamond}h =P\bigl((f\diamond g)\diamond h\bigr)  =P\bigl(f\diamond(g\diamond h)\bigr)  =f\mathbin{\bar\diamond}(g\mathbin{\bar\diamond}h).$$
Locality bilinearity follows from locality bilinearity of $\diamond$ and linearity of $P$. If $\diamond$ is commutative, then $P(f\diamond g)=P(g\diamond f)$ for every independent pair $f,g$, so $\bar\diamond$ is commutative. Finally, $P$ preserves the grading and fixes $1$. Thus $\Q E_0=P(\Q E)$ inherits the connected grading, and $1$ is its unit.
\end{proof}

Apply this construction with $E=L\cala$ and $E_0=L_\preceq\cala$, and let 
\begin{align}\label{Order-preserving-map}
P_\preceq\colon\Q L\cala\to\Q L_\preceq\cala
\end{align}
denote the projection associated with the direct sum above.
For independent words $u,v\in L_\preceq\cala$, define their {\bf locality ordered shuffle product} by
\begin{equation}\label{eq:oshuffleinterleaving}
u\,\bar{\shap}\,v:=P_\preceq(u\,\shap\,v).
\end{equation}
Extend this product bilinearly to independent pairs in $\Q L_\preceq\cala$.
Lemmas~\ref{lem:nonoshuffleideal} and~\ref{prop:oderprojection} give the following result.

\begin{coro}
The triple $(\Q L_\preceq\cala,\top,\bar{\shap})$ is a locality commutative algebra with a connected grading by word length and with the empty word $1$ as its unit.
\end{coro}

We now give a recursion for the locality ordered shuffle product. For every $u\in L_\preceq\cala$, we have
$$1\,\bar{\shap}\,u=u\,\bar{\shap}\,1=u.$$
For a finite subset $S\subseteq\cala$ and a nonempty subset $D\subseteq S$, set
\begin{equation}\label{eq:ordered-admissibility}
\varepsilon_S(D):=
\begin{cases}
1, & \text{if there is no $z\in S\setminus D$ and $c\in D$ with $z\prec c$,}\\
0, & \text{otherwise.}
\end{cases}
\end{equation}
Thus $\varepsilon_S(D)=1$ if and only if $D$ is a lower order ideal of $S$ with its induced partial order. In particular, for $c\in S$,
$$\varepsilon_S(\{c\})=1\quad\Longleftrightarrow\quad c\text{ is a minimal element of }S.$$

\begin{lemma}\label{lem:firstletterprojection}
Let $S\subseteq\cala$ be finite and nonempty, and let $c\in S$. For every locality word $w$ with $\rmsupp(w)=S\setminus\{c\}$, we have
\begin{equation}\label{eq:first-letter-projection}
P_\preceq(x_cw)=\varepsilon_S(\{c\})\,x_cP_\preceq(w).
\end{equation}
\end{lemma}

\begin{proof}
Since $c\notin\rmsupp(w)$, the word $x_cw$ is a locality word. By Definition \ref{def:orderedword},
$$x_cw\in L_\preceq\cala \quad\Longleftrightarrow\quad  w\in L_\preceq\cala\ \text{and no }z\in S\setminus\{c\}\text{ satisfies }z\prec c.$$
Then \eqref{eq:first-letter-projection} follows from the definitions of $\varepsilon_S(\{c\})$ and $P_\preceq$.
\end{proof}

\begin{prop}\label{prop:oshufflerecursion}
Let $u=x_a u'$ and $v=x_b v'$ be independent nonempty words in $L_\preceq\cala$, and set $S=\rmsupp(u)\sqcup\rmsupp(v)$. Then
\begin{equation}\label{eq:oshuffleproduct}
u\,\bar{\shap}\,v =\varepsilon_S(\{a\})\,x_a(u'\,\bar{\shap}\,v) +\varepsilon_S(\{b\})\,x_b(u\,\bar{\shap}\,v').
\end{equation}
\end{prop}

\begin{proof}
The tail of an ordered word is ordered, and its support is contained in that of the original word. Thus
$$u',v'\in L_\preceq\cala,\qquad u'\, \top\, v,\qquad u\, \top\, v',$$
so both products on the right-hand side of \eqref{eq:oshuffleproduct} are defined.
The classical shuffle recursion gives
$$u\,\shap\,v=x_a(u'\,\shap\,v)+x_b(u\,\shap\,v').$$
Every basis word in $u'\,\shap\,v$ has support $S\setminus\{a\}$, and every basis word in $u\,\shap\,v'$ has support $S\setminus\{b\}$. By Lemma \ref{lem:firstletterprojection} and linearity of $P_\preceq$,
\begin{align*}
P_\preceq\bigl(x_a(u'\,\shap\,v)\bigr) & =\varepsilon_S(\{a\})\,x_aP_\preceq(u'\,\shap\,v) =\varepsilon_S(\{a\})\,x_a(u'\,\bar{\shap}\,v),\\
P_\preceq\bigl(x_b(u\,\shap\,v')\bigr) & =\varepsilon_S(\{b\})\,x_bP_\preceq(u\,\shap\,v')  =\varepsilon_S(\{b\})\,x_b(u\,\bar{\shap}\,v').
\end{align*}
Adding these identities and using \eqref{eq:oshuffleinterleaving} gives \eqref{eq:oshuffleproduct}.
\end{proof}

\begin{example}\label{ex:wordinx_ij}
Take the partially ordered alphabet $(\cald,\preceq)$ of Section \ref{ss:partitions}, and write $x_{i,j}$ for the letter indexed by $(i,j)$.
\begin{enumerate}[label=(\arabic*)]
\item The word $w=x_{1,1}x_{1,1}x_{2,2}$ is not a locality word, since the letter $x_{1,1}$ occurs twice.
\item The locality word $w=x_{2,1}x_{1,1}$ fails to be ordered, since $(1,1)\prec(2,1)$.
\item The word $w=x_{1,1}x_{2,1}x_{1,2}$ is ordered and has support $\rmsupp(w)=\{(1,1),(2,1),(1,2)\}$.
\item Let $f=x_{1,3}x_{4,2}+x_{4,2}x_{1,3}$ and $g=x_{2,4}x_{3,4}$. Then $f,g\in\Q L_\preceq\cald$ and $f\, \top\, g$.
\end{enumerate}
\end{example}

\begin{example}
We compute $f\,\bar{\shap}\,g$ for $f=x_{1,3}x_{4,2}+x_{4,2}x_{1,3}$ and $g=x_{2,4}x_{3,4}$ from Example \ref{ex:wordinx_ij}. Among the four indices, $(1,3)\prec(2,4)\prec(3,4)$, and $(4,2)$ is incomparable with each of the other three. By~\eqref{eq:oshuffleproduct},
\begin{align*}
x_{1,3}x_{4,2}\,\bar{\shap}\,x_{2,4}x_{3,4} & =x_{1,3}\bigl(x_{4,2}\,\bar{\shap}\,x_{2,4}x_{3,4}\bigr)\\
&=x_{1,3}x_{4,2}x_{2,4}x_{3,4}   +x_{1,3}x_{2,4}\bigl(x_{4,2}\,\bar{\shap}\,x_{3,4}\bigr)\\
&=x_{1,3}x_{4,2}x_{2,4}x_{3,4}  +x_{1,3}x_{2,4}x_{4,2}x_{3,4}  +x_{1,3}x_{2,4}x_{3,4}x_{4,2},
\end{align*}
and
$$x_{4,2}x_{1,3}\,\bar{\shap}\,x_{2,4}x_{3,4} =x_{4,2}\bigl(x_{1,3}\,\bar{\shap}\,x_{2,4}x_{3,4}\bigr)  =x_{4,2}x_{1,3}x_{2,4}x_{3,4}.$$
By locality bilinearity,
$$f\,\bar{\shap}\,g  =x_{4,2}x_{1,3}x_{2,4}x_{3,4}+x_{1,3}x_{4,2}x_{2,4}x_{3,4} +x_{1,3}x_{2,4}x_{4,2}x_{3,4}+x_{1,3}x_{2,4}x_{3,4}x_{4,2}.$$
\end{example}

\subsection{The ordered shuffle product on words with relations}

\begin{definition}
A word $w\in\calr\cala$ is an {\bf ordered word with relations} if its underlying word $\underline{w}$ belongs to $L_\preceq\cala$. We denote the set of all ordered words with relations by $\calr_\preceq\cala$.
\end{definition}

As in Section~\ref{ss:chenconedecomposition}, each $w\in\calr_\preceq\cala$ corresponds to a partially open Chen cone $C(w)$.
The subset $\calr_\preceq\cala$ inherits its locality relation from $\calr\cala$. And $(\Q\calr_\preceq\cala,\top)$ is a locality subspace of $(\Q\calr\cala,\top)$. For $u,v\in\calr_\preceq\cala$,  \eqref{eq:suppcone} gives
$$u\, \top\, v  \quad\Longleftrightarrow\quad  \underline{u}\, \top\, \underline{v}  \quad\Longleftrightarrow\quad  \rmsupp(u)\cap\rmsupp(v)=\varnothing  \quad\Longleftrightarrow\quad  C(u)\, \top\, C(v).$$

The space $\Q\calr_\preceq\cala$ is a direct summand of $\Q\calr\cala$.
The analogue of the projection in~\eqref{Order-preserving-map} for words with relations is the linear map $\bar{P}_\preceq\colon\Q\calr\cala\to\Q\calr_\preceq\cala$ defined on basis words by
$$\bar{P}_\preceq(w)=
\begin{cases}
w, & \underline{w}\in L_\preceq\cala,\\
0, & \underline{w}\in C_\preceq\cala.
\end{cases}$$
For independent words $u,v\in\calr_\preceq\cala$, define their {\bf ordered shuffle product on words with relations} by
\begin{equation}\label{eq:orshuffleprojection}
u\,\bar{\shap}_{\calr}\,v:=\bar{P}_\preceq(u\,\shap_{\calr}\,v).
\end{equation}
Extend this product bilinearly to independent pairs in $\Q\calr_\preceq\cala$.

By Definition \ref{def:relationshuffle}, passing to underlying words takes the shuffle product on words with relations to the ordinary shuffle product. The proof of Lemma \ref{lem:nonoshuffleideal} therefore applies to $\shap_{\calr}$ and shows that $\ker\bar{P}_\preceq$ is a two-sided locality ideal. Since $\bar{P}_\preceq$ preserves the grading by word length, Proposition \ref{prop:relationshuffle} and Lemma \ref{prop:oderprojection} give the following corollary.

\begin{coro}\label{coro:orshuffle}
The product $\bar{\shap}_{\calr}$ is well defined and makes $(\Q\calr_\preceq\cala,\top,\bar{\shap}_{\calr})$ a locality algebra with a connected grading by word length and with the empty word $1$ as its unit.
\end{coro}

For independent $u,v\in\calr_\preceq\cala$, let $\Lambda$ again denote the set of cones in the special subdivision of $C(u)\times C(v)$. By Proposition \ref{prop:RtoC} and \eqref{eq:orshuffleprojection},
$$C(u\,\bar{\shap}_{\calr}\,v)=\sum_{\substack{C(w)\in\Lambda\\ \underline{w}\in L_\preceq\cala}}C(w).$$

We can also compute $\bar{\shap}_{\calr}$ using labelled words. A double locality word $u\in L\cala L$ is an {\bf ordered double locality word} if $\underline{u}\in L_\preceq\cala$. Let $L_\preceq\cala L$ denote the set of all such words. It inherits its locality relation from $L\cala L$. And $(\Q L_\preceq\cala L,\top)$ is a locality subspace of $(\Q L\cala L,\top)$.

The space $\Q L_\preceq\cala L$ is a direct summand of $\Q L\cala L$. Let $\widetilde{P}_\preceq\colon\Q L\cala L\to\Q L_\preceq\cala L$ denote the projection that retains precisely the basis terms whose underlying words are ordered. For independent $u,v\in L_\preceq\cala L$, define their {\bf labelled ordered shuffle product} by
\begin{equation}\label{eq:loshuffle}
u\,\bar{\shap}\,v:=\widetilde{P}_\preceq(u\,\shap\,v).
\end{equation}
Extend this product by bilinearity to independent pairs in $\Q L_\preceq\cala L$.

For nonempty independent words $u,v\in L_\preceq\cala L$, we compute $u\,\bar{\shap}\,v$ by applying the recursion \eqref{eq:oshuffleproduct} with $S=\rmsuppl(u)\sqcup\rmsuppl(v)$ and retaining the original label of each letter.

Since a labelled word is ordered precisely when its underlying word is ordered, the proof of Lemma \ref{lem:nonoshuffleideal} also shows that $\ker\widetilde{P}_\preceq$ is a two-sided locality ideal. The projection $\widetilde{P}_\preceq$ preserves the grading by word length and fixes the empty word. Lemma \ref{prop:oderprojection} now gives the following result.

\begin{prop}
The triple $(\Q L_\preceq\cala L,\top,\bar{\shap})$ is a locality commutative algebra with a connected grading by word length and with the empty word $1$ as its unit.
\end{prop}

Recall the map $\Phi\colon\Q L\cala L\to\Q\calr\cala$ from Section \ref{ss:RationShuffle}. By \eqref{eq:phiprop} and the convention $\Phi(1)=1$, $\Phi$ preserves underlying words. Hence
$$\Phi\circ\widetilde{P}_\preceq=\bar{P}_\preceq\circ\Phi.$$
By Lemma \ref{lem:orderedlifts}, every tuple of pairwise independent words $w_1,\ldots,w_r\in\calr_\preceq\cala$ admits an ordered lift. Each word in such a lift belongs to $L_\preceq\cala L$.

\begin{coro}\label{cor:orlifts}
Let $r\ge 2$ and let $w_1,\ldots,w_r\in\calr_\preceq\cala$ be pairwise independent. For every ordered lift $(\widetilde w_1,\ldots,\widetilde w_r)$ of $(w_1,\ldots,w_r)$, we have
\begin{equation}\label{eq:orshuffle-lifts}
w_1\,\bar{\shap}_{\calr}\,\cdots\,\bar{\shap}_{\calr}\,w_r = \Phi\bigl(\widetilde w_1\,\bar{\shap}\,\cdots\,\bar{\shap}\,\widetilde w_r\bigr).
\end{equation}
\end{coro}

\begin{proof}
For $r=2$, the compatibility of $\Phi$ with the two projections and Definition~\ref{def:relationshuffle} give
$$\Phi(\widetilde w_1\,\bar{\shap}\,\widetilde w_2)=\Phi\bigl(\widetilde{P}_\preceq(\widetilde w_1\,\shap\,\widetilde w_2)\bigr)=\bar{P}_\preceq\bigl(\Phi(\widetilde w_1\,\shap\,\widetilde w_2)\bigr)=\bar{P}_\preceq(w_1\,\shap_{\calr}\,w_2)=w_1\,\bar{\shap}_{\calr}\,w_2.$$
For $r>2$, every label in a basis word of the product of the first $r-1$ lifts is smaller than every label in $\widetilde w_r$. Thus we may apply the two-factor identity term by term. Locality bilinearity then gives the result by induction on $r$.
\end{proof}

\begin{example}
Let $\cala=\{a,b\}$ with $a\prec b$. An ordered lift of $(x_a,x_b)$ is $(x_a^1,x_b^2)$. Thus
\begin{align*}
x_a\,\bar{\shap}_{\calr}\,x_b
 &=\bar{P}_\preceq(x_a\,\shap_{\calr}\,x_b) =\bar{P}_\preceq\bigl(\Phi(x_a^1x_b^2+x_b^2x_a^1)\bigr)\\
 &=\bar{P}_\preceq\bigl((x_a\le x_b)+(x_b<x_a)\bigr)  =(x_a\le x_b).
\end{align*}
Interchanging the labels gives a pair of lifts that is no longer ordered. We then have
$$\Phi(x_a^2\,\bar{\shap}\,x_b^1)=\Phi(x_a^2x_b^1)=(x_a<x_b)\ne (x_a\le x_b)=\Phi(x_a^2)\,\bar{\shap}_{\calr}\,\Phi(x_b^1).$$
Thus $\Phi$ need not be a locality algebra homomorphism for the ordered shuffle products.
\end{example}

\subsection{Row decomposition of Schur functions}\label{ss:StoFrow}

We equip the alphabet $\cald=\Z_{\ge 1}^2$ with the coordinatewise partial order of Section \ref{ss:partitions}.
Let $\lambda=(\lambda_1,\ldots,\lambda_k)\vdash m$, with $m\ge 1$.
In a semistandard Young tableau, entries increase weakly from left to right along each row.
We encode this condition on row $j$ by the word with relations
$$r_j:=(x_{1,j}\le\cdots\le x_{\lambda_j,j})\in\calr_\preceq\cald  \qquad(1\le j\le k).$$
The row words have pairwise disjoint supports. Taking their ordered shuffle product from the top row to the bottom row gives
$$r_\lambda:=r_k\,\bar{\shap}_{\calr}\,\cdots\,\bar{\shap}_{\calr}\,r_1.$$

Numbering the cells row by row from top to bottom and from left to right within each row gives the labelling
$$\rho\colon D_\lambda\longrightarrow[m], \qquad  \rho(i,j):=\sum_{h=j+1}^k\lambda_h+i.$$
Set $\widetilde r_j:=x_{1,j}^{\rho(1,j)}\cdots x_{\lambda_j,j}^{\rho(\lambda_j,j)}\in L_\preceq\cald L$.
By construction, $\Phi(\widetilde r_j)=r_j$, and $(\widetilde r_k,\ldots,\widetilde r_1)$ is an ordered lift of $(r_k,\ldots,r_1)$. By \eqref{eq:orshuffle-lifts},
$$r_\lambda=\Phi\bigl(\widetilde r_k\,\bar{\shap}\,\cdots\,\bar{\shap}\,\widetilde r_1\bigr).$$

Let $\mathcal V_\lambda$ denote the set of words with relations that occur in the expansion of $r_\lambda$.
The following subdivision of Young cones for a partition corresponds to the decomposition indexed by linear extensions in the theorem of $P$-partitions for labelled posets \cite[Theorem 6.2]{Stanley1972}.

\begin{prop}\label{pp:RowExp}
The row product and the Young cone satisfy
$$r_\lambda=\sum_{v\in\mathcal V_\lambda}v,\qquad  T_\lambda=\bigsqcup_{v\in\mathcal V_\lambda}C(v).$$
\end{prop}

\begin{proof}
Since the row words have pairwise disjoint supports, it follows from  Definition \ref{def:relationshuffle} and \eqref{eq:orshuffleprojection} that every basis word occurring in $r_\lambda$ has coefficient $1$. This proves the first identity.

Since each row is totally ordered, every $u\in L_\preceq\cald$ with $\rmsupp(u)=D_\lambda$ satisfies
$$u|_{\rmsupp(r_j)}=\underline{r_j}\qquad(1\le j\le k).$$
It follows from \eqref{eq:loshuffle} and \eqref{eq:phiprop} that the map
$$\mathcal V_\lambda\longrightarrow  \{u\in L_\preceq\cald\mid \rmsupp(u)=D_\lambda\}, \qquad v\longmapsto\underline{v}$$
is a bijection.

Fix $z\in\R_{\ge 0}^{D_\lambda}$. For each $a\in D_\lambda$, set $p_a:=(z_a,\rho(a))$.
Since $\rho$ is injective, arranging these pairs in increasing lexicographic order yields a unique sequence $p_{a_1},\ldots,p_{a_m}$. Set
$$v_z:=\Phi(x_{a_1}^{\rho(a_1)}\cdots x_{a_m}^{\rho(a_m)})\in\calr\cald.$$
Combining the expression for $r_\lambda$ in terms of an ordered lift with \eqref{eq:phiprop} and \eqref{eq:chenconeword}, we find that for every $v\in\mathcal V_\lambda$,
$$z\in C(v)\iff v=v_z.$$

The labelling $\rho$ increases from left to right along each row and decreases from bottom to top along each column.
In view of the above bijection, the order-convexity of $D_\lambda$, and Definition \ref{def:ssytcone}, we obtain
\begin{align*}
v_z\in\mathcal V_\lambda
 &\iff \underline{v_z}\in L_\preceq\cald\\
 &\iff p_{i,j}<_{\mathrm{lex}}p_{i+1,j} \quad\text{and}\quad p_{i,j}<_{\mathrm{lex}}p_{i,j+1}\\
 &\iff z_{i,j}\le z_{i+1,j} \quad\text{and}\quad z_{i,j}<z_{i,j+1}\\
 &\iff z\in T_\lambda.
\end{align*}
Here $p_{i,j}=p_{(i,j)}$, and each inequality is required whenever both cells involved belong to $D_\lambda$.
Hence $T_\lambda=\bigsqcup_{v\in\mathcal V_\lambda}C(v)$.
\end{proof}

Applying $\frakf_m$ to the disjoint subdivision in Proposition \ref{pp:RowExp} and using Definition \ref{def:schurseries} together with   \eqref{eq:seriesdisjointunion} and \eqref{eq:chen-fundamental} gives the following expansion.

\begin{coro}\label{cor:StoFrow}
For a nonempty partition $\lambda\vdash m$, we have
\begin{equation}\label{eq:S-row-F}
s_\lambda(\bfx)=(\frakf_m\circ C)(r_\lambda) =\sum_{v\in\mathcal V_\lambda}F_{\comp_m(D(v))}(\bfx).
\end{equation}
\end{coro}

For the empty partition, set $r_\varnothing=1$ and $\mathcal V_\varnothing=\{1\}$. Then $T_\varnothing=C(1)$ and $s_\varnothing=F_\varnothing=1$.

For $v\in\mathcal V_\lambda$,   $\underline{v}=x_{a_1}\cdots x_{a_m}$, where $a_s=(i_s,j_s)\in D_\lambda$.
Place $s$ in cell $a_s$ for $1\le s\le m$. By the proof of Proposition \ref{pp:RowExp}, this filling gives a bijection from $\mathcal V_\lambda$ to the set of standard Young tableaux of shape $\lambda$.
By \eqref{eq:phiprop} and the definition of $\rho$,
$$D(v)=\{s\in[m-1]\mid \rho(a_s)>\rho(a_{s+1})\}  =\{s\in[m-1]\mid j_s<j_{s+1}\}.$$
Thus \eqref{eq:S-row-F} recovers the classical expansion of a Schur function in the basis of fundamental quasisymmetric functions \cite{Gessel1984}.

\begin{example}
Let $\lambda=(3,2)$. The row words are $r_2=(x_{1,2}\le x_{2,2})$ and $r_1=(x_{1,1}\le x_{2,1}\le x_{3,1})$.
The row labelling $\rho$ and the corresponding ordered lift of $(r_2,r_1)$ are given by
\begin{equation*}
\begin{ytableau}
 x_{1,2}^{1} & x_{2,2}^{2}\\
 x_{1,1}^{3} & x_{2,1}^{4} & x_{3,1}^{5}
 \end{ytableau}
 \qquad
 \widetilde r_2=x_{1,2}^{1}x_{2,2}^{2}, \quad  \widetilde r_1=x_{1,1}^{3}x_{2,1}^{4}x_{3,1}^{5}.
\end{equation*}
To compute the labelled ordered shuffle product defined in \eqref{eq:loshuffle}, we apply the recursion \eqref{eq:oshuffleproduct} using the partial order on the underlying cells. This gives
\begin{align*}
\widetilde r_2\,\bar{\shap}\,\widetilde r_1
&=x_{1,1}^{3}\bigl(x_{1,2}^{1}x_{2,2}^{2}\,\bar{\shap}\,x_{2,1}^{4}x_{3,1}^{5}\bigr)\\
&=x_{1,1}^{3}x_{1,2}^{1}\bigl(x_{2,2}^{2}\,\bar{\shap}\,x_{2,1}^{4}x_{3,1}^{5}\bigr) +x_{1,1}^{3}x_{2,1}^{4}\bigl(x_{1,2}^{1}x_{2,2}^{2}\,\bar{\shap}\,x_{3,1}^{5}\bigr)\\
&=x_{1,1}^{3}x_{1,2}^{1}x_{2,1}^{4}x_{3,1}^{5}x_{2,2}^{2}+x_{1,1}^{3}x_{1,2}^{1}x_{2,1}^{4}x_{2,2}^{2}x_{3,1}^{5}+x_{1,1}^{3}x_{2,1}^{4}x_{3,1}^{5}x_{1,2}^{1}x_{2,2}^{2}\\ 
&\quad +x_{1,1}^{3}x_{2,1}^{4}x_{1,2}^{1}x_{3,1}^{5}x_{2,2}^{2}+x_{1,1}^{3}x_{2,1}^{4}x_{1,2}^{1}x_{2,2}^{2}x_{3,1}^{5}.
\end{align*}
Applying $\Phi$ term by term and using Corollary \ref{cor:orlifts}, we obtain
\begin{equation}\label{eq:example23row}
\begin{aligned}
r_2\,\bar{\shap}_{\calr}\,r_1
 &=\Phi\bigl(\widetilde r_2\,\bar{\shap}\,\widetilde r_1\bigr)\\
 &=(x_{1,1}<x_{1,2}\le x_{2,1}\le x_{3,1}<x_{2,2})+(x_{1,1}<x_{1,2}\le x_{2,1}<x_{2,2}\le x_{3,1})\\
 &\quad+(x_{1,1}\le x_{2,1}\le x_{3,1}<x_{1,2}\le x_{2,2})+(x_{1,1}\le x_{2,1}<x_{1,2}\le x_{3,1}<x_{2,2})\\
 &\quad+(x_{1,1}\le x_{2,1}<x_{1,2}\le x_{2,2}\le x_{3,1}).
\end{aligned}
\end{equation}
Corollary \ref{cor:StoFrow} now gives
$$s_{(3,2)}=F_{(1,3,1)}+F_{(1,2,2)}+F_{(3,2)}+F_{(2,2,1)}+F_{(2,3)}.$$
\end{example}

\begin{remark}
As the proof of Proposition~\ref{pp:RowExp} shows, strict increase of the tableau entries up each column requires the labels to decrease from bottom to top, that is, $\rho(i,j)>\rho(i,j+1)$.
Under our convention for ordered lifts, this requires $r_{j+1}$ to precede $r_j$ in the product for $1\le j<k$. Thus the row words must be multiplied in order from the top row to the bottom row.

For example, let $\lambda=(1,1)$. Then $r_1=x_{1,1}$ and $r_2=x_{1,2}$. By \eqref{eq:orshuffle-lifts},
\begin{align*}
r_2\,\bar{\shap}_{\calr}\,r_1 & =\Phi(x_{1,2}^1\,\bar{\shap}\,x_{1,1}^2)=(x_{1,1}<x_{1,2}),\\
r_1\,\bar{\shap}_{\calr}\,r_2 & =\Phi(x_{1,1}^1\,\bar{\shap}\,x_{1,2}^2)=(x_{1,1}\le x_{1,2}).
\end{align*}
The latter product allows $t_{1,1}=t_{1,2}$, contrary to the strict increase along columns required in the definition of $T_\lambda$.
\end{remark}

\subsection{Column decomposition of Schur functions}\label{subsec:schur-column-decomposition}
We now derive the corresponding decomposition of Schur functions using columns.
We retain the notation of Section~\ref{ss:StoFrow}.
Let $\lambda=(\lambda_1,\ldots,\lambda_k)\vdash m$ be a nonempty partition, and write $\widetilde\lambda=(\mu_1,\ldots,\mu_l)$ for its conjugate. Then
$$l=\lambda_1,\qquad \mu_i=\#\{j\in[k]\mid\lambda_j\ge i\} \qquad(1\le i\le l).$$
In a semistandard Young tableau, entries increase strictly from bottom to top along each column.
We encode this condition on column $i$ by the word with relations
$$c_i:=(x_{i,1}<\cdots<x_{i,\mu_i})\in\calr_\preceq\cald \qquad(1\le i\le l).$$
The column words have pairwise disjoint supports. Taking their ordered shuffle product from left to right gives
$$c_\lambda:=c_1\,\bar{\shap}_{\calr}\,\cdots\,\bar{\shap}_{\calr}\,c_l.$$

Numbering the cells column by column from left to right and from top to bottom within each column gives the labelling
$$\omega\colon D_\lambda\longrightarrow[m], \qquad \omega(i,j):=\sum_{h=1}^i\mu_h-j+1.$$
Set $\widetilde c_i:=x_{i,1}^{\omega(i,1)}\cdots x_{i,\mu_i}^{\omega(i,\mu_i)}\in L_\preceq\cald L$.
By construction, $\Phi(\widetilde c_i)=c_i$, and $(\widetilde c_1,\ldots,\widetilde c_l)$ is an ordered lift of $(c_1,\ldots,c_l)$. By \eqref{eq:orshuffle-lifts},
$$c_\lambda=\Phi\bigl(\widetilde c_1\,\bar{\shap}\,\cdots\,\bar{\shap}\,\widetilde c_l\bigr).$$

As before, $\mathcal V_\lambda$ denotes the set of words with relations occurring in the row product $r_\lambda$.

\begin{prop}\label{prop:column-D}
Let $v\in\mathcal V_\lambda$ and  $\underline{v}=x_{a_1}\cdots x_{a_m}\in L_\preceq\cald$. Then
\begin{equation}\label{eq:Dow}
D(v)=\{s\in[m-1]\mid\rho(a_s)>\rho(a_{s+1})\}  =\{s\in[m-1]\mid\omega(a_s)>\omega(a_{s+1})\}.
\end{equation}
Consequently,
\begin{equation}\label{eq:crequality}
c_\lambda=\sum_{v\in\mathcal V_\lambda}v=r_\lambda.
\end{equation}
\end{prop}

\begin{proof}
Since each column is totally ordered and the column supports are pairwise disjoint, it follows from the definition of the ordered shuffle product and the bijection in the proof of Proposition \ref{pp:RowExp} that
$$\underline{c_1}\,\bar{\shap}\,\cdots\,\bar{\shap}\,\underline{c_l}  =\sum_{\substack{u\in L_\preceq\cald\\ \rmsupp(u)=D_\lambda}}u =\sum_{v\in\mathcal V_\lambda}\underline{v}.$$
It remains to compare the descent positions of the two labellings on each underlying word.
Let $x_a$ and $x_b$ be consecutive letters of $\underline{v}$, in that order, with $a=(i,j)$ and $b=(h,p)$. Since $\underline{v}$ is ordered, the definitions of $\rho$ and $\omega$ give
$$\rho(a)>\rho(b)\quad\Longleftrightarrow\quad j<p, \qquad  \omega(a)>\omega(b)\quad\Longleftrightarrow\quad h\le i.$$
If $h\le i$, then $p\le j$ would imply $b\prec a$, since the cells are distinct. This contradicts the order of their letters in $\underline{v}$, so $j<p$.
Conversely, suppose that $j<p$. If $i<h$, then order-convexity of $D_\lambda$ gives $(h,j)\in D_\lambda$, with
$$(i,j)\prec(h,j)\prec(h,p).$$
The letter $x_{h,j}$ would therefore occur strictly between $x_a$ and $x_b$ in $\underline{v}$, contradicting their adjacency. Thus $j<p$ if and only if $h\le i$.
Combining this equivalence with~\eqref{eq:phiprop} gives~\eqref{eq:Dow}. The two labellings therefore give the same word with relations for each underlying word, proving \eqref{eq:crequality}.
\end{proof}

By \eqref{eq:crequality}, Proposition \ref{pp:RowExp}, and Corollary \ref{cor:StoFrow}, we obtain
\begin{align}
T_\lambda & =\bigsqcup_{v\in\mathcal V_\lambda}C(v),\label{eq:column28-cones}\\
s_\lambda(\bfx) & =(\frakf_m\circ C)(c_\lambda)=\sum_{v\in\mathcal V_\lambda}F_{\comp_m(D(v))}(\bfx). \label{eq:column28-schur-expansion}
\end{align}
For the empty partition, set $c_\varnothing=1=r_\varnothing$.

\begin{example}
Take $\lambda=(3,2)$ as before. Its conjugate is $\widetilde\lambda=(2,2,1)$, and the three column words are
$$c_1=(x_{1,1}<x_{1,2}),\qquad c_2=(x_{2,1}<x_{2,2}),\qquad c_3=x_{3,1}.$$
The column labelling $\omega$ and the corresponding ordered lift of $(c_1,c_2,c_3)$ are given by
\begin{equation*}
\begin{ytableau}
x_{1,2}^{1} & x_{2,2}^{3}\\
x_{1,1}^{2} & x_{2,1}^{4} & x_{3,1}^{5}
\end{ytableau}
\qquad
\widetilde c_1=x_{1,1}^{2}x_{1,2}^{1}, \quad \widetilde c_2=x_{2,1}^{4}x_{2,2}^{3}, \quad \widetilde c_3=x_{3,1}^{5}.
\end{equation*}
To compute the labelled ordered shuffle product defined in \eqref{eq:loshuffle}, we apply the recursion~\eqref{eq:oshuffleproduct} using the partial order on the underlying cells. For the first two columns this gives
$$\widetilde c_1\,\bar{\shap}\,\widetilde c_2=x_{1,1}^{2}x_{1,2}^{1}x_{2,1}^{4}x_{2,2}^{3}  +x_{1,1}^{2}x_{2,1}^{4}x_{1,2}^{1}x_{2,2}^{3}.$$
Taking the ordered shuffle product with $\widetilde c_3$ gives
\begin{align*}
\widetilde c_1\,\bar{\shap}\,\widetilde c_2\,\bar{\shap}\,\widetilde c_3
&=x_{1,1}^{2}x_{1,2}^{1}x_{2,1}^{4}x_{3,1}^{5}x_{2,2}^{3}+x_{1,1}^{2}x_{1,2}^{1}x_{2,1}^{4}x_{2,2}^{3}x_{3,1}^{5}+x_{1,1}^{2}x_{2,1}^{4}x_{3,1}^{5}x_{1,2}^{1}x_{2,2}^{3}\\
&\quad+x_{1,1}^{2}x_{2,1}^{4}x_{1,2}^{1}x_{3,1}^{5}x_{2,2}^{3}+x_{1,1}^{2}x_{2,1}^{4}x_{1,2}^{1}x_{2,2}^{3}x_{3,1}^{5}.
\end{align*}
Applying $\Phi$ term by term gives the five words with relations in \eqref{eq:example23row}. By \eqref{eq:column28-schur-expansion},
$$s_{(3,2)}=F_{(1,3,1)}+F_{(1,2,2)}+F_{(3,2)}+F_{(2,2,1)}+F_{(2,3)}.$$
\end{example}

\section{The ordered quasi-shuffle product}\label{sec:ordered-quasi-shuffle}

In this section we introduce the ordered quasi-shuffle product and use it to get the expansion of $s_\lambda$ in the basis of monomial quasisymmetric functions.

\subsection{Block words and the quasi-shuffle product}

Let $\cala$ be the base alphabet and denote the set of its nonempty finite subsets by
$$\cals\cala:=\{B\subseteq\cala\mid 0<|B|<\infty\}.$$
We regard $\cals\cala$ as an alphabet and write $x_B$ for an occurrence of the letter $B\in\cals\cala$.
We call a finite word on this alphabet a {\bf block word} and denote the set of all block words, including the empty word $1$, by $W\cals\cala$.
The convention $x_{\{a\}}=x_a$ gives a natural embedding $W\cala\hookrightarrow W\cals\cala$.

For a nonempty block word $w=x_{B_1}\cdots x_{B_r}$, we define its {\bf number of blocks} and its {\bf length in base letters}, respectively, by
$$d(w):=r,\qquad |w|_{\cala}:=\sum_{i=1}^r|B_i|.$$
We set $d(1)=|1|_{\cala}=0$.
In particular, for $w\in W\cala$, we have $d(w)=|w|_{\cala}=|w|$, where $|w|$ is the word length defined in Section~\ref{ss:localitywords}.

Set union makes $\cals\cala$ a commutative semigroup and hence gives rise to the quasi-shuffle product
$$\star\colon\Q W\cals\cala\times\Q W\cals\cala\longrightarrow\Q W\cals\cala$$
(cf.~\cite[Section~2]{Hoffman2000}).
Explicitly, for $A,B\in\cals\cala$ and $u,v\in W\cals\cala$, we have
$$1\star u=u\star1=u,$$
\begin{equation}\label{eq:qshuafflerecursion}
(x_Au)\star(x_Bv)=x_A\bigl(u\star(x_Bv)\bigr)+x_B\bigl((x_Au)\star v\bigr)+x_{A\cup B}(u\star v).
\end{equation}

The following proposition is a consequence of \cite[Theorem~2.1]{HoffmanIhara2017}.

\begin{prop}\label{prop:oqsalgebra}
$(\Q W\cals\cala,\star)$ is a commutative $\Q$-algebra with the empty word $1$ as its unit.
\end{prop}

\begin{example}
For distinct $a,b\in\cala$, the recursion \eqref{eq:qshuafflerecursion} gives
$$x_a\star x_b=x_ax_b+x_bx_a+x_{\{a,b\}}.$$
Here $x_ax_b\ne x_bx_a$, whereas $x_{\{a,b\}}=x_{\{b,a\}}$. Moreover,
$$|x_ax_b|_{\cala}=|x_{\{a,b\}}|_{\cala}=2,\qquad d(x_ax_b)=2,\qquad d(x_{\{a,b\}})=1.$$
If both factors are $x_a$, then
$$x_a\star x_a=2x_ax_a+x_a.$$
The two words on the right have lengths $2$ and $1$ in base letters, respectively.
Thus $\star$ does not preserve the grading by $|\,\cdot\,|_{\cala}$ on $\Q W\cals\cala$.
\end{example}

In general, $|A\cup B|=|A|+|B|$ if and only if $A\cap B=\varnothing$.
This observation motivates the following definition.

\begin{definition}\label{def:oqs-locality}
A nonempty block word $w=x_{B_1}\cdots x_{B_r}\in W\cals\cala$ is a {\bf locality block word} if
$$B_i\cap B_j=\varnothing\qquad(1\le i<j\le r).$$
We include the empty word $1$ among the locality block words and denote the set of all locality block words by $\calb\cala$.
\end{definition}

For a nonempty locality block word $w=x_{B_1}\cdots x_{B_r}$, we define its {\bf base support} and its {\bf level map}, respectively, by
$$\rmsuppb(w):=\bigsqcup_{j=1}^r B_j,\qquad \ell_w\colon\rmsuppb(w)\longrightarrow\Z_{\ge 1},\quad \ell_w(a):=i\quad(a\in B_i).$$
The block sizes determine a composition $\alpha(w):=(|B_1|,\ldots,|B_r|)\vDash |w|_{\cala}$.
For the empty word, we set $\rmsuppb(1)=\alpha(1)=\varnothing$ and take $\ell_1$ to be the empty map.

For $u,v\in\calb\cala$, we define independence by
$$u\, \top\, v\quad\Longleftrightarrow\quad \rmsuppb(u)\cap\rmsuppb(v)=\varnothing$$
and extend this relation to $\Q\calb\cala$.
For every $w\in\calb\cala$, we have $|w|_{\cala}=|\rmsuppb(w)|$.
On the naturally embedded subset $L\cala\subseteq\calb\cala$, independence again amounts to disjointness of supports.

\begin{prop}\label{prop:oqs-locality-aleg}
$(\Q\calb\cala,\top,\star)$ is a locality commutative algebra with a connected grading by length in base letters $|\,\cdot\,|_{\cala}$ and with the empty word $1$ as its unit.
\end{prop}

\begin{proof}
Let $u,v\in\calb\cala$ be independent.
By Definition~\ref{def:oqs-locality} and independence, the blocks of $u$ and $v$ taken together are pairwise disjoint.
It follows from the recursion \eqref{eq:qshuafflerecursion} that every basis word $t$ occurring in $u\star v$ belongs to $\calb\cala$ and satisfies
\begin{equation}\label{eq:oqs-support-length}
\rmsuppb(t)=\rmsuppb(u)\sqcup\rmsuppb(v),\qquad  |t|_{\cala}=|u|_{\cala}+|v|_{\cala}.
\end{equation}
Thus $\star$ maps independent pairs into $\Q\calb\cala$ and preserves the grading by length in base letters.

For pairwise independent $f,g,h\in\Q\calb\cala$, the support identity in \eqref{eq:oqs-support-length} and the extension of independence via basis expansions give $(f\star g)\, \top\, h$.
This proves stability of polar subsets under the product.
Locality bilinearity, commutativity, and locality associativity follow from Proposition~\ref{prop:oqsalgebra}.
Since $\rmsuppb(1)=\varnothing$, the empty word is independent of every element and remains the unit.
It is the only basis word of length zero, so the degree-zero component is $\Q\cdot 1$ and the grading is connected.
\end{proof}

For a nonempty locality block word $w=x_{B_1}\cdots x_{B_r}$, define the associated {\bf level-set cone} by
$$C_{\calb}(w):=\left\{t\in\R_{\ge 0}^{\cala}\;\middle|\;
\begin{aligned}
t_a&=t_b &&(a,b\in B_j,\ 1\le j\le r),\\
t_a&<t_b &&(a\in B_j,\ b\in B_{j+1},\ 1\le j<r),\\
t_a&=0   &&(a\notin\rmsuppb(w))
\end{aligned}
\right\}.$$
Thus the coordinates are equal within each block, and their common values increase strictly from block to block.
For the empty word, we set $C_{\calb}(1):=\{0\}$.

\begin{remark}
In general, a level-set cone is not a Chen cone.
\end{remark}

With $\frakf_m$ as in Definition \ref{def:pointsgeneratseries}, for every $w\in\calb\cala$, it follows from \eqref{eq:coneshomo} and Definition \ref{def:quasisymmetricfunc} that
\begin{equation}\label{eq:level-monomial}
\frakf_{|w|_{\cala}}(C_{\calb}(w))=M_{\alpha(w)}(\bfx).
\end{equation}

Let $S\subseteq\cala$ be finite. Given $t\in\R_{\ge 0}^{S}$, we can group the coordinate index set $S$ according to the components of $t$: 
$$S=\sqcup _{i=1}^rB_i,$$
such that 
$$ t_a=t_b (a,b\in B_j,\ 1\le j\le r),\qquad  t_a<t_b (a\in B_j,\ b\in B_{j+1},\ 1\le j<r).$$
This gives a unique $w\in\calb\cala$ with $\rmsuppb(w)=S$ and $t\in C_{\calb}(w)$. Hence
\begin{equation}\label{eq:level-partition}
\R_{\ge 0}^{S}=\bigsqcup_{\substack{w\in\calb\cala\\ \rmsuppb(w)=S}}C_{\calb}(w).
\end{equation}
For $w\in\calb\cala$ with $S=\rmsuppb(w)$, we also write $\ell_w$ for the vector $(\ell_w(a))_{a\in S}$.
Then $\ell_w\in C_{\calb}(w)$, and for every $t\in C_{\calb}(w)$ and all $a,b\in S$, we have
\begin{equation}\label{eq:level-comparison}
t_a<t_b\quad\Longleftrightarrow\quad\ell_w(a)<\ell_w(b),\qquad
t_a=t_b\quad\Longleftrightarrow\quad\ell_w(a)=\ell_w(b).
\end{equation}

Now let $v\in\calr\cala$, and set $m=|v|$ and $S=\rmsupp(v)$.
By \eqref{eq:chenconeword}, \eqref{eq:level-partition}, and \eqref{eq:level-comparison}, we have
\begin{equation}\label{eq:conetolevelcome}
C(v)=\bigsqcup_{\substack{w\in\calb\cala\\ \rmsuppb(w)=S,\ \ell_w\in C(v)}}C_{\calb}(w).
\end{equation}
Applying $\frakf_m$ to both sides of \eqref{eq:conetolevelcome} and using \eqref{eq:chen-fundamental} and \eqref{eq:level-monomial}, we recover \eqref{eq:fmrefinement} for $\beta=\comp_m(D(v))$.
We define the {\bf refinement map} $\Psi\colon\Q\calr\cala\longrightarrow\Q\calb\cala$ by sending each basis word $v$ to the formal sum of the block words indexing this subdivision and extending linearly. Thus
\begin{equation}\label{eq:oqs-refinement}
\Psi(v):=\sum_{\substack{w\in\calb\cala\\ \rmsuppb(w)=S,\ \ell_w\in C(v)}}w.
\end{equation}
In particular, $\Psi(1)=1$.

As in Section~\ref{ss:chenconedecomposition}, we write $\times$ for the Minkowski sum.
We also extend the notion of restriction from Section~\ref{ss:localitywords} to locality block words.
For $w\in\calb\cala$ and $I\subseteq\cala$, the {\bf restriction} $w|_I$ is obtained by intersecting each block of $w$ with $I$ and retaining the nonempty intersections in their original order.

\begin{prop}
Let $u,v\in\calb\cala$ be independent, and set $I=\rmsuppb(u)$ and $J=\rmsuppb(v)$.
Define
$$\calw(u,v):=\{w\in\calb\cala\mid \rmsuppb(w)=I\sqcup J,\ w|_I=u,\ w|_J=v\}.$$
Then
\begin{equation}\label{eq:levelconeproduct}
C_{\calb}(u)\times C_{\calb}(v)=\bigsqcup_{w\in\calw(u,v)}C_{\calb}(w),
\qquad
u\star v=\sum_{w\in\calw(u,v)}w.
\end{equation}
\end{prop}

\begin{proof}
Both identities are immediate if either word is empty. Suppose that $u$ and $v$ are nonempty.

Given $t\in\R_{\ge 0}^{I\sqcup J}$, let $w$ be the unique locality block word with $\rmsuppb(w)=I\sqcup J$ and $t\in C_{\calb}(w)$, as in \eqref{eq:level-partition}.
Since $I\cap J=\varnothing$, the definitions of the Minkowski sum and restriction give
$$t\in C_{\calb}(u)\times C_{\calb}(v) \quad\Longleftrightarrow \quad t|_I\in C_{\calb}(u)\ \text{and}\ t|_J\in C_{\calb}(v) \quad \Longleftrightarrow\quad w|_I=u\ \text{and}\ w|_J=v.$$
The first identity follows from the uniqueness of $w$.

We prove the second identity by induction on $d(u)+d(v)$.
Write $u=x_Au'$ and $v=x_Bv'$.
By the definition of restriction, the first block of a word in $\calw(u,v)$ is $A$, $B$, or $A\sqcup B$.
Partitioning $\calw(u,v)$ according to this first block gives
$$\calw(u,v)=\{x_Aw'\mid w'\in\calw(u',v)\} \sqcup\{x_Bw'\mid w'\in\calw(u,v')\}\quad\sqcup\{x_{A\sqcup B}w'\mid w'\in\calw(u',v')\}.$$
Taking the formal sum of the words on each side, we obtain the second identity from the induction hypothesis and the recursion \eqref{eq:qshuafflerecursion}.
\end{proof}

In the shuffle subdivision \eqref{eq:cone-bullet-recursion} of Section~\ref{ss:chenconedecomposition}, the order of the two input cones determines which region contains the locus of equality.
In the quasi-shuffle subdivision \eqref{eq:levelconeproduct}, the first blocks $A$ and $B$ of the two words merge into a single first block $A\sqcup B$ whenever their coordinate values coincide.
Since $\calw(u,v)=\calw(v,u)$, this subdivision is independent of the order of the two cones.
For the correspondence between subdivisions of open Chen cones and the quasi-shuffle product, see \cite[Section~2]{GPZ2014}.

\begin{prop}\label{prop:RBrelation}
The refinement map
$$\Psi\colon(\Q\calr\cala,\top,\shap_{\calr})\longrightarrow(\Q\calb\cala,\top,\star)$$
is a unital graded locality algebra homomorphism.
\end{prop}

\begin{proof}
By \eqref{eq:oqs-refinement}, every basis word $w$ occurring in $\Psi(v)$ satisfies $\rmsuppb(w)=\rmsupp(v)$ and $|w|_{\cala}=|v|$.
Hence $\Psi$ preserves independence and the grading.

Let $u,v\in\calr\cala$ be independent, and set $S=\rmsupp(u)\sqcup\rmsupp(v)$.
Let $\Lambda$ denote the set of terminal regions in the shuffle subdivision of $C(u)\times C(v)$ described in Section~\ref{ss:chenconedecomposition}.
By Proposition~\ref{prop:RtoC} and \eqref{eq:oqs-refinement}, we have
$$u\,\shap_{\calr}\,v=\sum_{C(z)\in\Lambda}z,\qquad \Psi(u)=\sum_p p,\qquad \Psi(v)=\sum_q q.$$
Since $u\, \top\, v$, it follows from \eqref{eq:conetolevelcome} and \eqref{eq:levelconeproduct} that
$$C(u)\times C(v)=\bigsqcup_{C(z)\in\Lambda} \bigsqcup_{\substack{w\in\calb\cala\\ \rmsuppb(w)=S,\ \ell_w\in C(z)}}C_{\calb}(w)=\bigsqcup_{p,q}\bigl(C_{\calb}(p)\times C_{\calb}(q)\bigr)=\bigsqcup_{p,q}\bigsqcup_{w\in\calw(p,q)}C_{\calb}(w).$$
By the uniqueness in \eqref{eq:level-partition} and the fact that $\ell_w\in C_{\calb}(w)$, both subdivisions are indexed by precisely the locality block words $w$ with $\rmsuppb(w)=S$ and $\ell_w\in C(u)\times C(v)$.
Taking the formal sum of these words and using \eqref{eq:oqs-refinement} and \eqref{eq:levelconeproduct}, we obtain
$$\Psi(u\,\shap_{\calr}\,v)=\sum_{\substack{w\in\calb\cala\\ \rmsuppb(w)=S,\ \ell_w\in C(u)\times C(v)}}w=\Psi(u)\star\Psi(v).$$
The result follows by locality bilinearity and the identity $\Psi(1)=1$.
\end{proof}

\subsection{The ordered quasi-shuffle product}

We now equip the base alphabet $\cala$ with a partial order $\preceq$.

\begin{definition}\label{def:oqs-admissible}
A locality block word $w\in\calb\cala$ is an {\bf ordered block word} if its level map $\ell_w$ is order-preserving, that is, if
$$a\prec b\quad\Longrightarrow\quad\ell_w(a)\le\ell_w(b)\qquad(a,b\in\rmsuppb(w)).$$
We include the empty word $1$ among the ordered block words and denote the set of all ordered block words by $\calb_\preceq\cala$.
\end{definition}

When all blocks are singletons, this condition reduces to that of Definition~\ref{def:orderedword}. It follows from the definition of restriction that $w|_I\in\calb_\preceq\cala$ for every $w\in\calb_\preceq\cala$ and every $I\subseteq\cala$.

The subset $\calb_\preceq\cala$ inherits its locality relation from $\calb\cala$. Thus $(\Q\calb_\preceq\cala,\top)$ is a locality subspace of $(\Q\calb\cala,\top)$.
Following the notation of Section~\ref{ss:oshuffleproduct}, let
$$P_\preceq\colon\Q\calb\cala\longrightarrow\Q\calb_\preceq\cala$$
denote the linear projection that retains precisely the ordered block words.

\begin{definition}
The {\bf ordered quasi-shuffle product} of independent elements $f,g\in\Q\calb_\preceq\cala$ is defined by
\begin{equation}\label{eq:oqs-definition}
f\,\bar\star\,g:=P_\preceq(f\star g).
\end{equation}
\end{definition}

For a finite subset $S\subseteq\cala$, set
$$O_S:=\{t\in\R_{\ge 0}^{S}\mid t_a\le t_b\quad(a,b\in S,\ a\prec b)\}.$$
Let $w\in\calb\cala$ have base support $S$.
By \eqref{eq:level-comparison} and Definition~\ref{def:oqs-admissible}, for every $t\in C_{\calb}(w)$ we have
\begin{equation}\label{eq:oqs-level-order}
t\in O_S\quad\Longleftrightarrow\quad\ell_w\in O_S\quad\Longleftrightarrow\quad w\in\calb_\preceq\cala.
\end{equation}
For independent $u,v\in\calb_\preceq\cala$ with $S=\rmsuppb(u)\sqcup\rmsuppb(v)$, it follows from \eqref{eq:levelconeproduct} and \eqref{eq:oqs-definition} that
$$\bigl(C_{\calb}(u)\times C_{\calb}(v)\bigr)\cap O_S=\bigsqcup_{w\in\calw(u,v)\cap\calb_\preceq\cala}C_{\calb}(w),\qquad u\,\bar\star\,v=\sum_{w\in\calw(u,v)\cap\calb_\preceq\cala}w.$$

\begin{prop}\label{thm:oqs-associative}
$(\Q\calb_\preceq\cala,\top,\bar\star)$ is a locality commutative algebra with a connected grading by length in base letters and with the empty word $1$ as its unit.
\end{prop}
\begin{proof}
By \eqref{eq:levelconeproduct} and the closure of ordered block words under restriction, the same argument as in the proof of Lemma~\ref{lem:nonoshuffleideal} shows that $\ker P_\preceq$ is a two-sided locality ideal with respect to $\star$.
The projection $P_\preceq$ preserves the grading and fixes the empty word.
The assertion now follows from Proposition~\ref{prop:oqs-locality-aleg} and Lemma~\ref{prop:oderprojection}.
\end{proof}

Using the coefficients $\varepsilon_S(D)$ defined in \eqref{eq:ordered-admissibility}, we obtain the following analogue of Proposition~\ref{prop:oshufflerecursion} for the ordered quasi-shuffle product.

\begin{prop}
For every $w\in\calb_\preceq\cala$, we have
$$1\,\bar\star\,w=w\,\bar\star\,1=w.$$
Let $u=x_Au'$ and $v=x_Bv'$ be independent nonempty words in $\calb_\preceq\cala$, where $A$ and $B$ are nonempty finite subsets of $\cala$.
Set $S=\rmsuppb(u)\sqcup\rmsuppb(v)$. Then
\begin{equation}\label{eq:oqs-recursion}
u\,\bar\star\,v=\varepsilon_S(A)x_A(u'\,\bar\star\,v)+\varepsilon_S(B)x_B(u\,\bar\star\,v')+\varepsilon_S(A\sqcup B)x_{A\sqcup B}(u'\,\bar\star\,v').
\end{equation}
\end{prop}

\begin{proof}
The first identity follows from the unit property.
For nonempty $u$ and $v$ as above, their tails satisfy
$$u',v'\in\calb_\preceq\cala,\qquad u'\, \top\, v,\quad u\, \top\, v',\quad u'\, \top\, v'.$$
Thus all three products on the right-hand side of \eqref{eq:oqs-recursion} are defined.
Let $\varnothing\ne D\subseteq S$ and let $t\in\calb\cala$ have base support $S\setminus D$.
By Definition~\ref{def:oqs-admissible}, $x_Dt$ is ordered if and only if $t$ is ordered and $D$ is a lower order ideal of $S$. Hence
$$P_\preceq(x_Dt)=\varepsilon_S(D)x_DP_\preceq(t).$$
Since $u\, \top\, v$, we may apply this identity term by term to the three summands in \eqref{eq:qshuafflerecursion}, with $D=A$, $D=B$, and $D=A\sqcup B$, respectively.
This gives \eqref{eq:oqs-recursion}.
\end{proof}

\begin{example}\label{ex:oqs-square}
Let $\lambda=(2,2)$ and equip $\cald=\Z_{\ge 1}^2$ with the coordinatewise partial order.
The Young diagram of $\lambda$ and the two column words are given by
\begin{equation*}
\begin{ytableau}
x_{1,2} & x_{2,2}\\
x_{1,1} & x_{2,1}
\end{ytableau},
\qquad
c_i=(x_{i,1}<x_{i,2}),\quad i=1,2.
\end{equation*}
The underlying words $\underline{c_1}$ and $\underline{c_2}$ are independent elements of $\calb_\preceq\cald$.
Applying the recursion \eqref{eq:oqs-recursion}, we obtain
\begin{equation}\label{eq:oqs22}
\begin{aligned}
\underline{c_1}\,\bar\star\,\underline{c_2}
&=x_{1,1}x_{1,2}\,\bar\star\,x_{2,1}x_{2,2}\\
&=x_{1,1}\bigl(x_{1,2}\,\bar\star\,(x_{2,1}x_{2,2})\bigr) +x_{\{(1,1),(2,1)\}}\bigl(x_{1,2}\,\bar\star\,x_{2,2}\bigr)\\
&=x_{1,1}x_{1,2}x_{2,1}x_{2,2} +x_{1,1}x_{2,1}x_{1,2}x_{2,2}+x_{1,1}x_{\{(1,2),(2,1)\}}x_{2,2} \\
&\quad+x_{1,1}x_{2,1}x_{\{(1,2),(2,2)\}}+x_{\{(1,1),(2,1)\}}x_{1,2}x_{2,2} +x_{\{(1,1),(2,1)\}}x_{\{(1,2),(2,2)\}}.
\end{aligned}
\end{equation}
\end{example}

\subsection{Compatibility of the ordered shuffle and ordered quasi-shuffle products}

By Proposition~\ref{prop:RBrelation}, the refinement map $\Psi$ satisfies $\Psi(u\,\shap_{\calr}\,v)=\Psi(u)\star\Psi(v)$ for all independent $u,v\in\calr\cala$.
We now determine when $\Psi$ remains multiplicative after projection onto ordered words with relations and ordered block words.

In Example~\ref{ex:oqs-square}, the two row words are $r_j=(x_{1,j}\le x_{2,j})$ for $j=1,2$.
Applying \eqref{eq:oqs-refinement} to the column and row words gives
$$\Psi(c_i)=\underline{c_i},\qquad \Psi(r_j)=\underline{r_j}+x_{\{(1,j),(2,j)\}}\qquad(i,j=1,2).$$
By \eqref{eq:Dow} and \eqref{eq:crequality},
\begin{align*}
r_2\,\bar{\shap}_{\calr}\,r_1 &=c_1\,\bar{\shap}_{\calr}\,c_2\\
&=(x_{1,1}\le x_{2,1}<x_{1,2}\le x_{2,2})+(x_{1,1}<x_{1,2}\le x_{2,1}<x_{2,2}).
\end{align*}
Applying $\Psi$ term by term and comparing with \eqref{eq:oqs22}, we obtain
$$\Psi(r_2\,\bar{\shap}_{\calr}\,r_1)=\Psi(c_1\,\bar{\shap}_{\calr}\,c_2)=\Psi(c_1)\,\bar\star\,\Psi(c_2).$$
If we first refine the two row words, the recursion \eqref{eq:oqs-recursion} gives
\begin{equation}\label{eq:oqs-or}
\begin{aligned}
&\Psi(r_2)\,\bar\star\,\Psi(r_1)-\Psi(r_2\,\bar{\shap}_{\calr}\,r_1)\\
&\quad=x_{\{(1,1),(1,2)\}}x_{2,1}x_{2,2}+x_{1,1}x_{1,2}x_{\{(2,1),(2,2)\}}+x_{\{(1,1),(1,2)\}}x_{\{(2,1),(2,2)\}}\\
&\qquad+x_{\{(1,1),(1,2),(2,1)\}}x_{2,2}+x_{1,1}x_{\{(1,2),(2,1),(2,2)\}}+x_{D_\lambda}.
\end{aligned}
\end{equation}

Let $z\in\calr\cala$ and set $S=\rmsupp(z)$. By \eqref{eq:oqs-refinement} and \eqref{eq:oqs-level-order},
\begin{equation}\label{eq:oqs-projected-refinement}
(P_\preceq\circ\Psi)(z)=\sum_{\substack{w\in\calb\cala\\ \rmsuppb(w)=S,\ \ell_w\in C(z)\cap O_S}}w.
\end{equation}
In particular, if $z\in\calr_\preceq\cala$, then $C(z)\subseteq O_S$, so $P_\preceq\Psi(z)=\Psi(z)$.
We continue to denote the restriction of $\Psi$ to $\Q\calr_\preceq\cala$ by
$$\Psi\colon\Q\calr_\preceq\cala\longrightarrow\Q\calb_\preceq\cala.$$

By Corollary~\ref{coro:orshuffle} and Proposition~\ref{thm:oqs-associative}, both $\bar{\shap}_{\calr}$ and $\bar\star$ satisfy locality associativity.
Let $r\ge 1$ and let $f_1,\ldots,f_r\in\Q\calr_\preceq\cala$ be pairwise independent.
We say that the products $\bar{\shap}_{\calr}$ and $\bar\star$ are {\bf compatible} on the ordered $r$-tuple $(f_1,\ldots,f_r)$ if
\begin{equation}\label{eq:oqs-compatibility}
\Psi(f_1\,\bar{\shap}_{\calr}\cdots\bar{\shap}_{\calr}\,f_r)
=\Psi(f_1)\,\bar\star\cdots\bar\star\,\Psi(f_r).
\end{equation}

Linearity of $\Psi$ and locality bilinearity of the two products allow us to expand both sides of \eqref{eq:oqs-compatibility} in terms of the basis words occurring in the $f_i$.
Let $u_1,\ldots,u_r\in\calr_\preceq\cala$ be pairwise independent and set
\begin{equation}\label{eq:oqs-common-region}
\begin{gathered}
I_i:=\rmsupp(u_i)\quad(1\le i\le r),\qquad S:=\bigsqcup_{i=1}^r I_i,\\
E:=\bigcup_{\substack{1\le i<j\le r\\ a\in I_i,\ b\in I_j,\ b\prec a}}\{t\in O_S\mid t_a=t_b\},\qquad
K:=\bigl(C(u_1)\times\cdots\times C(u_r)\bigr)\cap O_S.
\end{gathered}
\end{equation}

\begin{prop}
With the above notation, we have
\begin{equation}\label{eq:oqs-factor-refinement}
\begin{aligned}
\Psi(u_1)\,\bar\star\cdots\bar\star\,\Psi(u_r) & =\sum_{\substack{w\in\calb\cala\\ \rmsuppb(w)=S,\ \ell_w\in K}}w,\\
\Psi(u_1\,\bar{\shap}_{\calr}\cdots\bar{\shap}_{\calr}\,u_r) & =\sum_{\substack{w\in\calb\cala\\ \rmsuppb(w)=S,\ \ell_w\in K\setminus E}}w.
\end{aligned}
\end{equation}
\end{prop}

\begin{proof}
Let $\Lambda$ denote the set of partially open Chen cones obtained by successively applying the shuffle subdivision to $C(u_1)\times\cdots\times C(u_r)$ from left to right.
Induction on $r$ using Proposition~\ref{prop:RtoC} together with \eqref{eq:Pproperty} and \eqref{eq:orshuffleprojection} gives
$$u_1\,\shap_{\calr}\cdots\shap_{\calr}\,u_r=\sum_{C(z)\in\Lambda}z,\qquad
u_1\,\bar{\shap}_{\calr}\cdots\bar{\shap}_{\calr}\,u_r=\sum_{\substack{C(z)\in\Lambda\\ \underline z\in L_\preceq\cala}}z.$$
Similarly, by \eqref{eq:Pproperty}, \eqref{eq:oqs-definition} and Proposition~\ref{prop:RBrelation}, we have
$$\Psi(u_1)\,\bar\star\cdots\bar\star\,\Psi(u_r)=(P_\preceq\circ\Psi)(u_1\,\shap_{\calr}\cdots\shap_{\calr}\,u_r)=\sum_{C(z)\in\Lambda}(P_\preceq\circ\Psi)(z).$$
Since $K=\bigsqcup_{C(z)\in\Lambda}\bigl(C(z)\cap O_S\bigr)$, the first identity follows from \eqref{eq:oqs-projected-refinement}.

Fix $C(z)\in\Lambda$ and $t\in C(z)$.
Since $\underline z|_{I_i}=\underline{u_i}\in L_\preceq\cala$ for each $1\le i\le r$, the subdivision rule \eqref{eq:cone-bullet-recursion} gives
\begin{align*}
\underline z\in L_\preceq\cala
&\quad\Longleftrightarrow\quad t\in O_S\ \text{and}\ t_b<t_a\quad(i<j,\ a\in I_i,\ b\in I_j,\ b\prec a)\\
&\quad\Longleftrightarrow\quad t\in O_S\setminus E.
\end{align*}
It follows that
\begin{equation}\label{eq:oqs-reversed-strict}
\bigsqcup_{\substack{C(z)\in\Lambda\\ \underline z\in L_\preceq\cala}}C(z) =\left(\bigsqcup_{C(z)\in\Lambda}C(z)\right)\cap\left(O_S\setminus E\right)=K\setminus E.
\end{equation}
The second identity now follows from \eqref{eq:oqs-refinement} and \eqref{eq:oqs-reversed-strict}.
\end{proof}

Subtracting the second identity in \eqref{eq:oqs-factor-refinement} from the first, we obtain
\begin{equation}\label{eq:oqs-difference}
\Psi(u_1)\,\bar\star\cdots\bar\star\,\Psi(u_r)-\Psi(u_1\,\bar{\shap}_{\calr}\cdots\bar{\shap}_{\calr}\,u_r)=\sum_{\substack{w\in\calb\cala\\ \rmsuppb(w)=S,\ \ell_w\in K\cap E}}w.
\end{equation}
By \eqref{eq:level-partition} and \eqref{eq:level-comparison}, the block cones corresponding to the block words on the right-hand side form a disjoint subdivision of $K\cap E$.

\begin{thm}\label{thm:oqs-compatibility}
Let $r\ge 1$ and let $f_1,\ldots,f_r\in\Q\calr_\preceq\cala$ be pairwise independent.
Grouping the terms of each $f_i$ by support, we obtain
$$f_i=\sum_I f_{i,I}\qquad(1\le i\le r),$$
where $f_{i,I}$ is the sum of all terms in $f_i$ whose basis words have support $I$.
Then \eqref{eq:oqs-compatibility} holds if and only if, for every choice of nonzero components $f_{1,I_1},\ldots,f_{r,I_r}$, at least one of the following conditions holds.
\begin{enumerate}[label=(\roman*),itemsep=0pt,topsep=3pt]
\item $\Psi(f_{1,I_1})\,\bar\star\cdots\bar\star\,\Psi(f_{r,I_r})=0$.
\item For every $1\le h<r$, the set $I_1\sqcup\cdots\sqcup I_h$ is a lower order ideal of $I_1\sqcup\cdots\sqcup I_r$.
\end{enumerate}
\end{thm}

\begin{proof}
The assertion is immediate if $r=1$ or if $f_i=0$ for some $i$.
Fix a tuple of nonzero components, set $S=\bigsqcup_{i=1}^r I_i$, and let
$$H:=\Psi(f_{1,I_1})\,\bar\star\cdots\bar\star\,\Psi(f_{r,I_r})=\sum_{\substack{w\in\calb_\preceq\cala\\ \rmsuppb(w)=S}}c_w\,w.$$
By \eqref{eq:oqs-factor-refinement}, \eqref{eq:oqs-difference} and locality bilinearity, we obtain
$$H-\Psi(f_{1,I_1}\,\bar{\shap}_{\calr}\cdots\bar{\shap}_{\calr}\,f_{r,I_r})
=\sum_{\substack{w\in\calb_\preceq\cala\\ \rmsuppb(w)=S,\ \ell_w\in E}}c_w\,w.$$
If \textup{(i)} holds, then all the coefficients $c_w$ vanish.
If \textup{(ii)} holds, no pair $a\in I_i$, $b\in I_j$ with $i<j$ satisfies $b\prec a$, so $E=\varnothing$.
In either case, the right-hand side vanishes.

Conversely, suppose that $H\ne 0$ and that $I:=\bigsqcup_{i=1}^h I_i$ is not a lower order ideal of $S$ for some $1\le h<r$.
Set $J=S\setminus I$.
Choose a basis word $w$ in $H$ with $c_w\ne 0$, let $t=\ell_w\in O_S$, and set
$$\delta:=\min_{\substack{a\in I,\ b\in J\\ b\prec a}}(t_a-t_b)\ge 0,\qquad
t'_c:=\begin{cases}
t_c,&c\in I,\\
t_c+\delta,&c\in J.
\end{cases}$$
This translation preserves all coordinate differences within $I$ and within $J$.
For $a\in I$ and $b\in J$, we have
$$a\prec b\ \Longrightarrow\ t'_a=t_a\le t_b\le t'_b,\qquad
b\prec a\ \Longrightarrow\ t'_b=t_b+\delta\le t_a=t'_a.$$
Thus $t'\in O_S$. For any pair $a,b$ attaining the minimum, we have $t'_a=t'_b$, so $t'\in E$.
Hence there is a unique ordered block word $w'$ such that $\rmsuppb(w')=S$ and $t'\in C_{\calb}(w')$.
For each $i$, choose any basis word $u_i$ occurring in $f_{i,I_i}$, and let $K$ be the corresponding region in \eqref{eq:oqs-common-region}.
Since each $I_i$ is contained in either $I$ or $J$, the translation preserves all comparisons between coordinates indexed by $I_i$.
Thus
$$\ell_w\in K\quad\Longleftrightarrow\quad t'\in K \quad\Longleftrightarrow\quad\ell_{w'}\in K.$$
By the first identity in \eqref{eq:oqs-factor-refinement}, $w$ and $w'$ have the same coefficient in $\Psi(u_1)\,\bar\star\cdots\bar\star\,\Psi(u_r)$.
Locality bilinearity therefore gives $c_{w'}=c_w\ne 0$.
Since $t'\in E$, it follows from \eqref{eq:level-comparison} that $\ell_{w'}\in E$.
Thus the difference above is nonzero, and \eqref{eq:oqs-compatibility} fails.
\end{proof}

Taking $f_i=u_i$ for $1\le i\le r$ in Theorem~\ref{thm:oqs-compatibility}, we see from \eqref{eq:level-partition}, \eqref{eq:level-comparison} and \eqref{eq:oqs-factor-refinement} that condition~\textup{(i)} is equivalent to $K=\varnothing$.
We thus obtain the following corollary.

\begin{coro}\label{cor:oqs-basis-compatibility}
With the notation of \eqref{eq:oqs-common-region}, the identity
\begin{equation}\label{eq:oqs-multiple-compatibility}
\Psi(u_1\,\bar{\shap}_{\calr}\cdots\bar{\shap}_{\calr}\,u_r)
=\Psi(u_1)\,\bar\star\cdots\bar\star\,\Psi(u_r)
\end{equation}
holds if and only if either $K=\varnothing$ or $I_1\sqcup\cdots\sqcup I_h$ is a lower order ideal of $S$ for every $1\le h<r$.
\end{coro}

\begin{remark}
Neither condition~\textup{(i)} in Theorem~\ref{thm:oqs-compatibility} nor the condition $K=\varnothing$ in Corollary~\ref{cor:oqs-basis-compatibility} can be omitted.
Let $\cala=\{a,b,c,d\}$, with $b\prec c$ and $d\prec a$ as the only strict order relations.
Take $u_1=(x_a<x_b)$ and $u_2=(x_c\le x_d)$. Then $I_1=\{a,b\}$ is not a lower order ideal of $S$, yet
$$K=\{t\in\R_{\ge 0}^S\mid t_a<t_b\le t_c\le t_d\le t_a\}=\varnothing.$$
Both sides of \eqref{eq:oqs-multiple-compatibility} therefore vanish.
\end{remark}

Combining Corollary~\ref{cor:oqs-basis-compatibility} with Proposition~\ref{prop:RBrelation}, we obtain the following corollary.

\begin{coro}
The refinement map
$$\Psi\colon(\Q\calr_\preceq\cala,\top,\bar{\shap}_{\calr})\longrightarrow(\Q\calb_\preceq\cala,\top,\bar\star)$$
is a locality algebra homomorphism if and only if any two distinct letters of $\cala$ are incomparable.
\end{coro}

We return to the case $\lambda=(2,2)$ in Example~\ref{ex:oqs-square}.
Since the support $\rmsupp(c_1)$ of the first column word is a lower order ideal of $D_\lambda$, Corollary~\ref{cor:oqs-basis-compatibility} shows that the two products are compatible on $(c_1,c_2)$.
For the ordered pair $(r_2,r_1)$, we have $K=O_{D_\lambda}$ and
$$K\cap E=O_{D_\lambda}\setminus T_\lambda=\{t\in K\mid t_{1,1}=t_{1,2}\}\cup\{t\in K\mid t_{2,1}=t_{2,2}\}.$$
The two sets on the right are described by $t_{1,1}=t_{1,2}\le t_{2,1}\le t_{2,2}$ and $t_{1,1}\le t_{1,2}\le t_{2,1}=t_{2,2}$, respectively.
Each is a disjoint union of four block cones, and their intersection is the union of two of these cones.
Thus, by \eqref{eq:oqs-difference}, the block words corresponding to the $4+4-2=6$ distinct block cones are precisely the six basis words on the right-hand side of \eqref{eq:oqs-or}.

\subsection{Monomial quasisymmetric expansion of Schur functions}

We retain the notation of Sections \ref{ss:StoFrow} and \ref{subsec:schur-column-decomposition}.
Let $\lambda=(\lambda_1,\ldots,\lambda_k)\vdash m$  with $m\ge 1$, and let $\widetilde\lambda=(\mu_1,\ldots,\mu_l)$ be its conjugate.
Since every inequality in the column word $c_i$ is strict, \eqref{eq:oqs-refinement} gives
$$d_i:=\Psi(c_i)=\underline{c_i}=x_{i,1}\cdots x_{i,\mu_i},\qquad C_{\calb}(d_i)=C(c_i)\qquad(1\le i\le l).$$
The block words $d_1,\ldots,d_l$ are pairwise independent. Set
$$d_\lambda:=d_1\,\bar\star\cdots\bar\star\,d_l.$$
For $w\in\calb\cald$ and $(i,j)\in\rmsuppb(w)$, we write $\ell_w(i,j)$ for $\ell_w((i,j))$.
Let
\begin{equation}\label{eq:oqs-column-strict}
\calb_\lambda:=\left\{w\in\calb_\preceq\cald\;\middle|\;
\begin{gathered}
\rmsuppb(w)=D_\lambda,\\
\ell_w(i,j)<\ell_w(i,j+1)\quad(1\le i\le l,\ 1\le j<\mu_i)
\end{gathered}
\right\}.
\end{equation}

\begin{prop}\label{prop:oqs-column-decomposition}
The column words $(c_1,\ldots,c_l)$ satisfy the compatibility identity \eqref{eq:oqs-multiple-compatibility}. Moreover,
\begin{equation}\label{eq:oqs-column-decomposition}
\begin{aligned}
\Psi(r_\lambda)&=\Psi(c_\lambda)=d_\lambda=\sum_{w\in\calb_\lambda}w,\\
T_\lambda&=\bigl(C_{\calb}(d_1)\times\cdots\times C_{\calb}(d_l)\bigr)\cap O_{D_\lambda}=\bigsqcup_{w\in\calb_\lambda}C_{\calb}(w).
\end{aligned}
\end{equation}
This disjoint subdivision of $T_\lambda$ refines the subdivision in \eqref{eq:column28-cones}. More precisely, for every $v\in\mathcal V_\lambda$, we have
\begin{equation}\label{eq:oqs-refines-linear-cone}
C(v)=\bigsqcup_{\substack{w\in\calb_\lambda\\ \ell_w\in C(v)}}C_{\calb}(w).
\end{equation}
\end{prop}

\begin{proof}
For each $1\le h<l$, the first $h$ columns form a lower order ideal of $D_\lambda$, namely
$$\bigsqcup_{i=1}^h\rmsupp(c_i)=\{(i,j)\in D_\lambda\mid i\le h\}.$$
Thus the column words satisfy the compatibility criterion of Theorem~\ref{thm:oqs-compatibility}.
Together with \eqref{eq:crequality}, this gives
$$\Psi(r_\lambda)=\Psi(c_\lambda)=\Psi(c_1)\,\bar\star\cdots\bar\star\,\Psi(c_l)=d_\lambda.$$

By the order-convexity of $D_\lambda$ and Definition~\ref{def:ssytcone},
$$\bigl(C(c_1)\times\cdots\times C(c_l)\bigr)\cap O_{D_\lambda}=T_\lambda.$$
Let $w\in\calb\cald$ have base support $D_\lambda$ and let $t\in C_{\calb}(w)$.
By \eqref{eq:level-comparison} and \eqref{eq:oqs-column-strict}, we have
$$t\in T_\lambda\quad\Longleftrightarrow\quad\ell_w\in T_\lambda\quad\Longleftrightarrow\quad w\in\calb_\lambda.$$
Now \eqref{eq:oqs-factor-refinement} and \eqref{eq:level-partition} give \eqref{eq:oqs-column-decomposition}.
Finally, for each $v\in\mathcal V_\lambda$, we have $C(v)\subseteq T_\lambda$ by \eqref{eq:column28-cones}.
Applying \eqref{eq:conetolevelcome} to $v$ therefore gives \eqref{eq:oqs-refines-linear-cone}.
\end{proof}

For the row words, we have $O_{D_\lambda}\subseteq C(r_k)\times\cdots\times C(r_1)$.
Applying \eqref{eq:oqs-factor-refinement} to $(r_k,\ldots,r_1)$ and comparing with \eqref{eq:oqs-column-decomposition}, we obtain
$$\Psi(r_k)\,\bar\star\cdots\bar\star\,\Psi(r_1)-d_\lambda=\sum_{\substack{w\in\calb\cald\\ \rmsuppb(w)=D_\lambda,\ \ell_w\in O_{D_\lambda}\setminus T_\lambda}}w.$$
If $k=1$, then $O_{D_\lambda}=T_\lambda$.
If $k\ge 2$, the right-hand side contains the one-block word $x_{D_\lambda}$, since its level map is constant and the first column has at least two cells.
Thus, for a nonempty partition $\lambda$, the sequence of row words $(r_k,\ldots,r_1)$ satisfies \eqref{eq:oqs-multiple-compatibility} if and only if $k=1$.

\begin{coro}\label{cor:oqs-schur-monomial}
The expansion of $s_\lambda$ in the monomial quasisymmetric basis is
\begin{equation}\label{eq:oqs-schur-monomial}
s_\lambda(\bfx)=(\frakf_m\circ C_{\calb})(d_\lambda)=\sum_{w\in\calb_\lambda}M_{\alpha(w)}(\bfx)=\sum_{\alpha\vDash m}k_{\lambda,\alpha}M_\alpha(\bfx),
\end{equation}
where, for every composition $\alpha\vDash m$,
\begin{equation}\label{eq:oqs-coefficient-descent}
\begin{aligned}
 k_{\lambda,\alpha}
 &=\#\{w\in\calb_\lambda\mid\alpha(w)=\alpha\}\\
 &=\#\{v\in\mathcal V_\lambda\mid D(v)\subseteq D(\alpha)\}
 =K_{\lambda,\alpha^+}.
\end{aligned}
\end{equation}
Here $\alpha^+$ is the partition obtained by rearranging the parts of $\alpha$ in weakly decreasing order, and $K_{\lambda,\alpha^+}$ is the Kostka number. In particular,
\begin{equation}\label{eq:schur-monomial-kostka}
 s_\lambda(\bfx)=\sum_{\alpha\vDash m}K_{\lambda,\alpha^+}M_\alpha(\bfx).
\end{equation}
\end{coro}

\begin{proof}
Apply $\frakf_m$ to the disjoint subdivision in \eqref{eq:oqs-column-decomposition}.
Using Definition~\ref{def:schurseries} together with \eqref{eq:seriesdisjointunion}, \eqref{eq:S-row-F}, and \eqref{eq:level-monomial}, we obtain
$$s_\lambda(\bfx)=(\frakf_m\circ C)(r_\lambda)=(\frakf_m\circ C_{\calb})(d_\lambda)=\sum_{w\in\calb_\lambda}M_{\alpha(w)}(\bfx).$$
Grouping the terms by $\alpha(w)$ gives \eqref{eq:oqs-schur-monomial} and the first counting formula for $k_{\lambda,\alpha}$.
Substituting \eqref{eq:fmrefinement} into \eqref{eq:column28-schur-expansion} and comparing coefficients of $M_\alpha(\bfx)$ gives the second counting formula.

For $\alpha=(\alpha_1,\ldots,\alpha_r)\vDash m$, the map $w\mapsto\ell_w$ gives a bijection
$$\{w\in\calb_\lambda\mid\alpha(w)=\alpha\}\longleftrightarrow
\{T\in\ssyt(\lambda)\mid T(D_\lambda)\subseteq[r],\ |T^{-1}(h)|=\alpha_h\ (1\le h\le r)\}.$$
The inverse sends $T$ to the block word $x_{T^{-1}(1)}\cdots x_{T^{-1}(r)}$.
By symmetry and the combinatorial interpretation of the Kostka numbers~\cite[Ch.~I, (6.4)]{Macdonald1995},
\begin{equation*}
 k_{\lambda,\alpha}
 =[x_1^{\alpha_1}\cdots x_r^{\alpha_r}]s_\lambda
 =[x_1^{\alpha_1^+}\cdots x_r^{\alpha_r^+}]s_\lambda
 =K_{\lambda,\alpha^+}.
\end{equation*}
This gives the last equality in \eqref{eq:oqs-coefficient-descent} and establishes \eqref{eq:schur-monomial-kostka}.
\end{proof}

For the empty partition, set $d_\varnothing=1$ and $\calb_\varnothing=\{1\}$.
Then $T_\varnothing=C_{\calb}(1)=\{0\}$ and $s_\varnothing=M_\varnothing=1$.

\begin{example}
Let $\lambda=(3,2)$, so that $\widetilde\lambda=(2,2,1)$.
The Young diagram of $\lambda$ and the three block words associated with its columns are given by
\begin{equation*}
\begin{ytableau}
x_{1,2} & x_{2,2}\\
x_{1,1} & x_{2,1} & x_{3,1}
\end{ytableau},
\quad d_1=x_{1,1}x_{1,2},\quad d_2=x_{2,1}x_{2,2},\quad d_3=x_{3,1}.
\end{equation*}
By Example~\ref{ex:oqs-square}, there are six basis words occurring in $d_1\,\bar\star\,d_2$.
We take the ordered quasi-shuffle product of each of these words with $d_3$.
For instance, the recursion \eqref{eq:oqs-recursion} gives
\begin{align*}
&\bigl(x_{\{(1,1),(2,1)\}}x_{\{(1,2),(2,2)\}}\bigr)\,\bar\star\,x_{3,1}\\
&\quad=x_{\{(1,1),(2,1)\}}x_{\{(1,2),(2,2)\}}x_{3,1}+x_{\{(1,1),(2,1)\}}x_{3,1}x_{\{(1,2),(2,2)\}}\\
&\qquad+x_{\{(1,1),(2,1)\}}x_{\{(1,2),(2,2),(3,1)\}}+x_{\{(1,1),(2,1),(3,1)\}}x_{\{(1,2),(2,2)\}}.
\end{align*}
Grouping the resulting $28$ basis words by $\alpha(w)$ and applying \eqref{eq:oqs-schur-monomial}, we obtain
\begin{align*}
s_{(3,2)}
={}&M_{(3,2)}+M_{(2,3)}+M_{(3,1,1)}+M_{(1,3,1)}+M_{(1,1,3)}\\
&+2\bigl(M_{(2,2,1)}+M_{(2,1,2)}+M_{(1,2,2)}\bigr)\\
&+3\bigl(M_{(2,1,1,1)}+M_{(1,2,1,1)}+M_{(1,1,2,1)}+M_{(1,1,1,2)}\bigr)+5M_{(1,1,1,1,1)}.
\end{align*}
\end{example}

\noindent
{\bf Acknowledgments.} This research is supported by
the National Natural Science Foundation of China (12471062, 12690015, W2612040).

\noindent
{\bf Declaration of AI Use.} Part of this paper was done with the help of AI. All mathematical content was
checked by the authors, who take full responsibility for it.

\renewcommand{\refname}{References}


\begin{thebibliography}{99}

\bibitem{AM2010}
M. Aguiar and S. A. Mahajan, \emph{Monoidal functors, species and Hopf algebras}, CRM Monograph Series, 29, Amer. Math. Soc., Providence, RI, 2010; MR2724388

\bibitem{AndersonFulton2023}
D. Anderson and W. Fulton, \emph{Equivariant cohomology in algebraic geometry},
Cambridge Univ. Press, Cambridge, 2023.

\bibitem{Chen1977}
K.-T. Chen, Iterated path integrals,
\emph{Bull. Amer. Math. Soc.} {\bf 83} (1977), no.~5, 831--879.

\bibitem{CGPZ2019}
P. Clavier, L. Guo, S. Paycha and B. Zhang,
An algebraic formulation of the locality principle in renormalisation,
\emph{Eur. J.  Math.} {\bf 5} (2019),
no.~2, 356--394; MR3946584

\bibitem{DS2026}
J. Diehl and L. Schmitz, Two-parameter sums signatures and corresponding quasisymmetric functions, \emph{J. Algebraic Combin.} {\bf 63} (2026), no.~1, Paper No. 4, 61 pp.; MR5002402

\bibitem{Fulton1993}
W. Fulton, \emph{Introduction to toric varieties}, Annals of Mathematics Studies, 131,
Princeton Univ. Press, Princeton, NJ, 1993.

\bibitem{Fulton1997}
W. Fulton, \emph{Young tableaux: With applications to representation theory and geometry},
London Mathematical Society Student Texts, 35, Cambridge Univ. Press, Cambridge, 1997.

\bibitem{Gessel1984}
I. M. Gessel,
Multipartite $P$-partitions and inner products of skew Schur functions,
in \emph{Combinatorics and Algebra} (Boulder, Colo., 1983), 289--301, Contemp. Math., 34, Amer. Math. Soc., Providence, RI, 1984; MR0777705

\bibitem{GPZ2014}
L. Guo, S. Paycha and B. Zhang,
Conical zeta values and their double subdivision relations,
\emph{Adv.  Math.} {\bf 252} (2014), 343--381; MR3144233

\bibitem{GZ2008}
L. Guo and B. Zhang,
Renormalization of multiple zeta values,
\emph{J. Algebra} {\bf 319} (2008), 3770--3809.

\bibitem{GZ2010}
L. Guo and B. Zhang,
Polylogarithms and multiple zeta values from free Rota-Baxter algebras,
\emph{Sci. China Math.} {\bf 53} (2010), no.~9, 2239--2258.

\bibitem{HarnadBalogh2021}
J. Harnad and F. Balogh, \emph{Tau functions and their applications},
Cambridge Monographs on Mathematical Physics, Cambridge Univ. Press, Cambridge, 2021.

\bibitem{Hoffman2000}
M. E. Hoffman,
Quasi-shuffle products,
\emph{J. Algebraic Combin.} {\bf 11} (2000), no. 1, 49--68; MR1747062

\bibitem{HoffmanIhara2017}
M. E. Hoffman and K. Ihara,
Quasi-shuffle products revisited,
\emph{J. Algebra} {\bf 481} (2017), 293--326; MR3639477

\bibitem{LR1934}
D. E. Littlewood and A. R. Richardson,
Group characters and algebra,
\emph{Philos. Trans. Roy. Soc. London Ser. A}
{\bf 233} (1934), 99--141.

\bibitem{LZ2027}
M. Liu and B. Zhang, Shuffle product of Young diagrams and the Littlewood-Richardson rules, in preparation

\bibitem{Macdonald1995}
I. G. Macdonald, \emph{ Symmetric functions and Hall polynomials}, second edition Reprint of the 2008 paperback edition [ MR1354144 ], 
Oxford Classic Texts in the Physical Sciences, Oxford Univ. Press, New York, 2015; MR3443860

\bibitem{ST2026}
L. Schmitz and N. Tapia, Free generators and Hoffman's isomorphism for the two-parameter shuffle algebra, \emph{Comm. Algebra} {\bf 54} (2026), no.~4, 1824--1848; MR5027895

\bibitem{Stanley1972}
R. P. Stanley, \emph{Ordered Structures and Partitions},  Memoirs of the American Mathematical Society, No. 119, Amer. Math. Soc., Providence, RI, 1972; MR0332509

\bibitem{Ziegler1995}
G. M. Ziegler, \emph{Lectures on Polytopes}, Graduate Texts in Mathematics, 152, Springer, New York, 1995; MR1311028

\end{thebibliography}
\end{document}